\documentclass[11pt,a4paper]{article}
\usepackage[T1]{fontenc}
\usepackage[margin=23mm,top=23mm,bottom=22mm]{geometry}
\usepackage{amsmath,amssymb,booktabs,array,xcolor,tikz,hyperref}
\definecolor{ink}{HTML}{182F40}
\definecolor{accent}{HTML}{006C65}
\hypersetup{colorlinks=true,linkcolor=accent,citecolor=accent,urlcolor=accent,
 pdftitle={Recoverability and Intervention Timing When AI Capabilities Outpace Oversight},
 pdfauthor={Duc Trung Hoang},
 pdfsubject={A finite-horizon stochastic control model}}
\newcommand{\Prb}{\mathbb P}

\newcommand{\N}{\mathrm N}
\newcommand{\PP}{\mathrm P}
\newcommand{\U}{\mathrm U}
\newcommand{\Off}{\mathrm O}
\newcommand{\Exp}{\mathrm E}
\newcommand{\Prot}{\mathrm R}

\newcommand{\smallhead}[1]{\par\medskip{\bfseries\color{ink}#1}\par\nobreak}

\numberwithin{equation}{section}
\newtheorem{definition}{Definition}[section]
\newtheorem{proposition}[definition]{Proposition}
\newtheorem{corollary}[definition]{Corollary}
\newenvironment{paperproof}{\par\noindent\emph{Proof.}\enspace}{\unskip\nobreak\hfill\rule{.55em}{.55em}\par}
\begin{document}
\begin{center}
{\LARGE\bfseries\color{ink} Recoverability and Intervention Timing\\[3pt]
When AI Capabilities Outpace Oversight}\\[8pt]
{\large Duc Trung Hoang}\\[3pt]
{\small Control, Robotics and Embodied AI Group\\
Department of Electrical and Photonics Engineering, Technical University of Denmark\\
{\O}rsteds Plads, Building 343, DK-2800 Kgs. Lyngby, Denmark\\
Corresponding author: \href{mailto:dtrho@dtu.dk}{dtrho@dtu.dk}}
\end{center}

\begin{abstract}
We prove two results about an operator's ability to shut down an autonomous system. First, under bounded rates and terminal regularity, we fix a physical state and compare optimal population survival with survival when the system is already off. Up to a quadratic remainder, the shortfall equals the time remaining multiplied by the smallest terminal excess hazard among the available responses. A positive coefficient puts the benchmark beyond reach sufficiently near the horizon, even for an operator with full information. Second, we decompose the survival cost of requesting a stop instead of executing it immediately into two signed contributions. The first measures excess exposure during the wait. The second measures the change in subsequent survival if command authority fails. The identity requires shared physical dynamics in the pending and off modes and state-preserving command transitions. We establish these results in a finite-state Markov model of artificial intelligence and oversight. In a synthetic deployment beginning in 2028, a request after nine years of expansion costs 4.76 percentage points of survival through 2100 relative to immediate execution. A policy trained by reinforcement learning gains 0.05 points over fixed protection when both can act at deployment. Comparing intervention at deployment with nine years of mandatory expansion gives 5.38 points for the separately trained policies and 5.34 points for fixed protection. These figures illustrate the model under specified rates.
\end{abstract}


\section{Introduction}
An operator sends a shutdown order while the command channel still works. Until the stop is verified, part of the system can remain active, and authority to complete the order can fail. The distinction matters in both directions. Continued operation can expose a population to excess risk or protect it against a background hazard. We ask whether the operator can still attain the survival probability of a system already off at the same time and in the same physical state. We also ask how much of the difference between requesting a stop and executing it immediately accrues during the wait, and how much is attributable to a subsequent loss of authority.

We address these questions in a finite-state jump process in which AI proficiency and oversight proficiency can grow at different rates. An operator can expand capacity, adopt protective operation or submit one irrevocable order. After submission, execution and loss of authority are competing transitions. Command failure leaves a live system running under a different operating rule. Extinction is a separate event. This distinction makes the survival consequences of a failed order depend on the state in which it fails and on the time left until the horizon.

For the first question, let $\tau$ be the time remaining and fix a live physical state $x$ with commands available. Proposition~\ref{prop:terminal} proves that the difference between off-state and optimal full-information survival is $\tau\gamma(x)+O(\tau^2)$ under bounded rates and terminal regularity. Here $\gamma(x)$ is the least terminal extinction intensity among continued expansion, protective operation and an immediate request, less the background intensity with the system off. A positive $\gamma(x)$ certifies a deficit for all sufficiently small $\tau>0$. The coefficient gives no sign when it vanishes. For an operator who sees warnings while environmental stress is hidden, Section~\ref{sec:values} gives bounds conditional on the observed history.

For the second question, Proposition~\ref{prop:execution} compares an instantaneous stop with a request following the same deployment history. When pending and off modes share physical transition rates and execution and failure preserve the physical state, the survival difference is the sum of two signed terms. The waiting term integrates excess extinction intensity along paths still alive and pending, weighted by off-state survival. The failure term weights a transition into loss of authority by the ensuing difference between off-state and locked-state survival. At a fixed order date, the mass still able to accept commands determines how these statewise differences enter the population comparison.

\smallhead{Relation to earlier work}
Fault trees and influence diagrams have been used to model pathways from AI deployment to catastrophe \cite{barrett}. A different line of work asks why an agent would allow an intervention. The off-switch game studies incentives to preserve a human's option to stop the agent \cite{offswitch}. Related formal accounts ask how learning responds to interruptions \cite{orseau}, what it means for an agent to follow shutdown instructions \cite{carey}, and when it will defer to a human who can choose to oversee it \cite{overman}. Experiments have measured whether models interfere with a shutdown mechanism when a task is unfinished \cite{schlatter}. Other experiments study weaker supervisors through training on weak labels \cite{burns}, judging a debate \cite{khan}, and monitoring the work of a stronger model \cite{greenblatt}. These studies motivate treating oversight and command reliability as distinct modeling choices. We specify the failure rate of pending orders as a model input. Deployment-specific estimates would require records of time spent pending and how each order ended.

The distinction between decision and execution has a history in stopping theory. {\O}ksendal studies a fixed lag before a stopping decision takes effect \cite{oksendal}, Lempa allows a phase-type distributed implementation delay \cite{lempa}, and Bruder and Pham include pending orders in the state for impulse control with execution delay \cite{bruder}. Mission-reliability models balance mission completion against system survival under shock-triggered abort rules \cite{levitinshock}, including when rescue takes a random time \cite{levitin}. Extensions couple abort decisions to the choice of protective equipment \cite{zhaoprotect}, the timing of observations \cite{yangsampling}, and the performance level maintained before abort \cite{qiuperformance}. The operating level of interest here is the load still running \emph{after} an order. It affects both exposure to extinction and the rates at which the order executes or command authority fails.

Finite-horizon optimality equations for continuous-time Markov decisions provide the control framework \cite{miller,guohorizon}. Probabilistic safety and reach-avoid problems use a prescribed set to define the event of interest \cite{abate,summers}, and stochastic viability asks from which initial states constraints can be met at a specified probability \cite{doyen}. Our comparison at each state uses the survival probability of that same state with AI already off. For partial observations, planning and safety can be formulated using information states \cite{kaelbling,lesser}. We use a feasible warning-based rule and a full-information optimum to bound performance. Time-discretization bounds are available for time-bounded reachability in continuous-time Markov games \cite{fearnley}. The grid refinements in Section~\ref{sec:experiments} assess the numerical sensitivity of the present stopping calculation.

Multi-state survival analysis distinguishes transitions into intermediate states from the final event \cite{puttermultistate}. With competing exits, the probability of a particular exit depends on all the exit rates \cite{andersencause}, and the effect of eliminating one exit requires a specified intervention \cite{youngcompeting}. This distinction matters for our second result. The cumulative incidence of command failure gives the probability that a pending order fails by the horizon. Its contribution to the survival gap also depends on subsequent survival in the state where authority is lost.

\smallhead{Numerical evidence}
We distinguish the beginning of deployment from the date at which a laboratory might first demonstrate a specified capability. \emph{AI 2027} constructs a scenario of rapid capability gains \cite{ai2027}, while researchers surveyed by Grace et al.\ assign a wide range of dates to machines outperforming humans at every task \cite{graceforecast}. Neither source estimates the date at which the modeled operator begins installing capacity. We therefore treat January 2028 as the primary deployment date, January 2027 as an earlier sensitivity case and January 2041 as a later comparison. The origin of the cohort and the survival endpoint are common to all three calendars.

Section~\ref{sec:experiments} reports numerical experiments with synthetic rates. In the 2028 scenario, after nine years of rapid expansion under slow oversight growth, failure accounts for 3.93 percentage points of the 4.76-point survival gap between an immediate stop and a pending request. Disabling pending failures raises survival by 3.65 points because the time spent waiting also changes. We also compute the last month at which a given policy meets a specified cohort survival target. The target, policy and deployment history all enter this calendar calculation.

Sundaresan et al.\ model an agent choosing how to respond to a human command \cite{sundaresan}. We take the supervisor's perspective after a request has been accepted: an agent may continue to run even when its instructions and the operator's intentions agree. Yan et al.\ study the related problem of transferring control as incidents accumulate (\href{https://arxiv.org/abs/2609.32083v2}{arXiv:2609.32083}). In Section~\ref{sec:early-rl} we train a supervisor to expand, protect or request an irrevocable stop using observable warnings. We compare learned and fixed policies at the same first decision date, then vary how long the operator must wait before making that first decision.

\section{The controlled Markov model}\label{sec:model}
\subsection{State space and information}
Time is measured in years from 1 January 2027. The terminal boundary $T=74$ is 1 January 2101, so survival to $T$ includes the whole of 2100. Deployment can begin at time $t_A$, the first date at which the operator may install AI capacity or safeguards. We take $t_A=1$ (January 2028) for the primary scenario, $t_A=0$ (January 2027) for the earlier launch and $t_A=14$ (January 2041) for the comparison in Appendix~\ref{sec:legacy}. Elapsed deployment time is $t-t_A$. A live physical state is $x=(c,g,z,w)$. Installed AI capacity $c$ and deployed safeguards $g$ each take values in $\{0,1,2,3\}$. Environmental stress $z$ and the observed warning $w$ are binary. Initially $c=g=0$, $\Prb(z=1)=0.20$, and $\Prb(w=1\mid z)=h_z$, with $(h_0,h_1)=(0.10,0.80)$. The operator observes $c,g,w$ and the proficiency scores below. Stress is latent.

The stress process switches at rates $q_{01}=0.08\ell$ and $q_{10}=0.30\ell$, where $\ell=-\log(0.62)/0.38$. These rates reproduce the one-year transition probabilities 0.08 and 0.30. A Poisson clock of rate one refreshes the warning. Conditional on $z$, its transition rates are $h_z$ from 0 to 1 and $1-h_z$ from 1 to 0. Stress and warnings continue to evolve after shutdown.

\subsection{Capacity, oversight and extinction intensities}
The operator allocates a fraction $u$ of investment to AI capacity and permits a fraction $v$ of installed capacity to operate. After $t_A$, upward jumps of one level occur at rates $0.32u$ for $c$ and $0.28(1-u)$ for $g$ until the respective ceiling of three is reached. Separately, AI proficiency $I$ and audit proficiency $J$ are dimensionless scores on a common scale. They obey
\begin{equation}
 \dot I=\eta_I I(1-I),\qquad \dot J=\eta_J J(1-J),\qquad
 I(t_A)=J(t_A)=I_0=0.20.                                      \label{eq:scores}
\end{equation}
We hold $\eta_I=0.10$ per year and compare $\eta_J\in\{0.05,0.10,0.15\}$, using 0.05 in the nominal case. Investment affects installed capacity and safeguards. The two proficiency trajectories are exogenous. Under slower oversight the ratio rises above one before returning toward one. Under faster oversight it falls below one after launch. The shared ceiling makes either discrepancy transient.

Write $d=vc/3$ for operating exposure, $s=g/3$ for safeguard coverage, and $e=(dI/J-s)_+$ for the excess audit load, where $y_+=\max(y,0)$. Conditional on a live state, the two annual extinction intensities are
\begin{align}
 \lambda_B(t,x,v)&=b_z\exp\{-ds[1+I(t)-I_0]\}, \label{eq:base}\\
 \lambda_A(t,x,v)&=k(1+z)\{0.05dI(t)/J(t)+e^2\}. \label{eq:ai}
\end{align}
We set $(b_0,b_1)=(0.0007,0.0030)$ and $k=0.004$ per year. AI can lower background risk when operating capacity and safeguards are both present. The square in \eqref{eq:ai} makes excess load costly. It is a structural assumption. The total killing rate is $\lambda=\lambda_B+\lambda_A$. At $v=0$ it reduces to $b_z$. The endpoint is survival through $T$. Loss of authority leads to a living state with a different transition law.

For the nominal rates, writing $y=\exp[-0.05(t-t_A)]$ gives $I/J=(1+4y)/(1+4y^2)$.
The ratio peaks at $(1+\sqrt{5})/2\simeq1.618$ about 23.5 years after launch.
At equal rates $I/J=1$ throughout. These comparisons change the growth of oversight while holding the AI proficiency trajectory, initial conditions, and background-risk parameters fixed.

\subsection{Command modes and admissible actions}
The command mode is observed. Each of four modes is paired with the 64 physical states. Extinction removes probability mass from these 256 live states.

\begin{center}\small
\begin{tabular}{@{}p{.17\linewidth}p{.77\linewidth}@{}}
\toprule Mode & Operating rule and available interventions\\ \midrule
$\N$ Normal & Choose rapid expansion, protective operation, or an irrevocable stop request. Authority may fail before an order is sent.\\
$\PP$ Pending & Investment stops. A fraction $\rho$ of installed capacity continues running until the request executes or authority fails.\\
$\U$ Locked & Ordinary commands have no effect. All installed capacity runs, with $c,g$ frozen. An independent rescue is allowed in one sensitivity case.\\
$\Off$ Off & AI is permanently stopped. Background hazards and environmental transitions continue.\\
\bottomrule
\end{tabular}\end{center}

In normal mode, expansion ($\Exp$) uses $(u,v)=(0.90,1)$. Protection ($\Prot$) sets $(u,v_0)=(0.15,0.50)$ if $w=1$ or $c>g$, and $(0.75,1)$ otherwise. It then applies $v=v_0\min(1,J/I)$. This action throttles immediately and continues to invest in safeguards. A stop request transfers $\N$ to $\PP$ immediately. The nominal protocol uses $\rho=1$. The alternatives $\rho=0.50$ and $0.25$ assume that a separate load cap takes effect as soon as the order is received. In all three cases, a subsequent command failure releases the cap and restores full installed load in $\U$. The alternatives describe three different shutdown designs.

The transition rates for loss before the order, verified execution, and failure after the order are
\begin{equation}
 q_{\N\U}=d(a_0+a_1e^2),\qquad
 \mu=q_{\PP\Off}=\frac{\mu_0}{1+e^2},\qquad
 \nu=q_{\PP\U}=\nu_0d(1+e^2).                       \label{eq:clocks}
\end{equation}
Each rate uses the operating fraction in its own mode. In particular, changing $\rho$ changes the pending extinction intensity, the execution rate and the failure rate together. The nominal parameters are $(a_0,a_1,\mu_0,\nu_0)=(0.001,0.03,1,0.04)$ per year. An independent rescue can take $\U$ to $\Off$ at rate $\xi$, with $\xi=0$ in the main analysis. Physical transitions in $(z,w)$ continue in every mode.

\subsection{Generator of the physical state}
Write $X_t=(c,g,z,w)$ for the physical state and $H_t$ for its command mode. A jump to a cemetery state $\dagger$ represents extinction. Let $Q_F$ be the generator when installed capacity and safeguards are frozen. For a test function $\phi$ on the physical states, put $r_{z,0}=h_z$, $r_{z,1}=1-h_z$. Then
\begin{align}
 (Q_F\phi)(x)
  &=q_{z,1-z}\big[\phi(c,g,1-z,w)-\phi(x)\big]\nonumber\\
  &\quad+r_{z,w}\big[\phi(c,g,z,1-w)-\phi(x)\big].\label{eq:frozen}
\end{align}
In normal mode, investment also changes the installed stocks. For $a\in\{\Exp,\Prot\}$,
\begin{align}
 (Q_a\phi)(x)&=(Q_F\phi)(x)
   +0.32\,u_a(x)\mathbf1_{\{c<3\}}\big[\phi(c+1,g,z,w)-\phi(x)\big]\nonumber\\
 &\quad+0.28(1-u_a(x))\mathbf1_{\{g<3\}}\big[\phi(c,g+1,z,w)-\phi(x)\big].
 \label{eq:physical}
\end{align}
At a ceiling the corresponding jump term is omitted. Both $Q_F$ and $Q_a$ have row sums zero. They act on column vectors of statewise values. Their transposes transport column vectors of probabilities. The extinction and command-mode transitions are added separately.

\section{The finite-horizon control problem}\label{sec:values}
\subsection{Admissible policies and backward equations}\label{sec:control}
Consider the postlaunch interval $[t_A,T]$ and let $\zeta$ be the extinction time. The following assumptions apply throughout Sections~\ref{sec:values} and~\ref{sec:results}.

\paragraph{Dynamics and information.}
The physical state and action sets are finite. Each natural transition has the specified predictable intensity given the past and the current operating action. The transition and killing rates are nonnegative functions of time, pre-jump state, mode and action, continuous in time on $[t_A,T]$. Let $R$ bound the \emph{total} natural exit rate uniformly over all live states, modes and actions, including extinction, and let $H$ bound the killing rate alone. Thinning a rate-$R$ Poisson process with independent marks constructs the process. After a stopping time the driving process has fresh independent increments, and the continuation policy may use the observed past. The number of natural jumps is almost surely finite. In \eqref{eq:scores}, $J$ stays strictly positive. On the compact time interval the rates in \eqref{eq:base}--\eqref{eq:clocks} satisfy the stated bounds and are Lipschitz in time.

A full-information policy uses the right-continuous, completed history of the physical state, command mode and survival. A warning-based policy has access to $(c,g,w)$, the mode and survival. Neither observes future Poisson events or marks. In normal mode $a_s\in\{\Exp,\Prot\}$ is predictable in the applicable history, and the request time $\sigma$ is a stopping time in that history. A policy may submit once, including immediately, or set $\sigma=\infty$. Submission transfers $\N$ to $\PP$ at the same physical state with no immediate killing. Execution requires a subsequent natural event. If the order responds to a natural jump, that jump is processed first and the order is accepted only if the resulting mode is normal and alive. Natural switches between live command modes also preserve $x$. The ideal instantaneous stop is a counterfactual used in \eqref{eq:pairing}. The admissible controls in the optimization are the two operating actions and the request just defined.

Let $\Pi_{\rm FI}$ denote the resulting full-information policy class. Conditional on being alive at $(t,x,h)$, the optimal survival probability is

\begin{equation}
 V_h(t,x)=\sup_{\pi\in\Pi_{\rm FI}}
       \Prb^\pi_{t,x,h}(\zeta>T),\qquad V_h(T,x)=1
       \quad(h\in\{\N,\PP,\U,\Off\}).
 \label{eq:control-value}
\end{equation}
In $\PP,\U,\Off$ the transition law fixes the continuation value. With $Q_a$ and $Q_F$ as in Section~\ref{sec:model}, put $f_a=\lambda(t,x,v_a)$ and $\ell_a=q_{\N\U}(t,x,v_a)$. The normal-mode generator acts on two continuation values by
\[
 \mathcal L_a[\phi,\psi]=Q_a\phi-f_a\phi+\ell_a(\psi-\phi).
\]
The terms account for physical-state transitions, extinction and loss of authority. Put $b=b_z$, $f_P=\lambda(t,x,\rho)$ and $f_U=\lambda(t,x,1)$. First-jump conditioning in the three uncontrolled modes gives
\begin{align}
 0&=(\partial_t+Q_F)V_{\Off}-bV_{\Off},\nonumber\\
 0&=(\partial_t+Q_F)V_{\U}-f_U V_{\U}+\xi(V_{\Off}-V_{\U}),\nonumber\\
 0&=(\partial_t+Q_F)V_{\PP}-f_P V_{\PP}
       +\mu(V_{\Off}-V_{\PP})+\nu(V_{\U}-V_{\PP}).
 \label{eq:back}
\end{align}
In normal mode the payoff from submitting an order at $(t,x)$ is $p_x(t)=V_{\PP}(t,x)$. For a vector $y$ on physical states, write
\[
 F_x(t,y)=\max_{a\in\{\Exp,\Prot\}}\big(\mathcal L_a[y,V_{\U}(t)]\big)(x).
\]
The passive system \eqref{eq:back} is a finite linear terminal-value problem with continuous bounded coefficients, so it has a unique $C^1$ solution. First-jump conditioning identifies this solution with the three passive survival probabilities. The normal value is the unique absolutely continuous vector $v$ with $v(T)=\mathbf1$ satisfying, componentwise almost everywhere,
\begin{equation}
 \max\{p_x(t)-v_x(t),\ \partial_t v_x(t)+F_x(t,v(t))\}=0 .
 \label{eq:obstacle}
\end{equation}
We prove this characterization for the stopping option explicitly. Its continuation operator is the finite-state Markov control operator \cite{miller}.

\begin{paperproof}
\emph{Existence.} The bounded rates give a uniform Lipschitz constant $L_F$ for $F(t,\cdot)$ in the maximum norm. On continuous vector functions set
\[
 (\Phi w)_x(t)=\max_{t\le r\le T}
       \left\{p_x(r)+\int_t^r F_x(s,w(s))\,\mathrm ds\right\}.
\]
The maximum exists by continuity. In the norm $\|w\|_\beta=\sup_t e^{-\beta(T-t)}\|w(t)\|_\infty$, the difference of two images is bounded by $(L_F/\beta)\|w-\widetilde w\|_\beta$. Thus $\Phi$ has a unique fixed point for $\beta>L_F$. The variable $r$ in this construction is a scalar auxiliary variable. Path-dependent stopping times remain admissible in the control problem.

For the fixed point $v$, put $A_x(t)=\int_{t_A}^t F_x(s,v(s))\,\mathrm ds$. Then $v_x(t)+A_x(t)$ is the maximum of $p_x(r)+A_x(r)$ over $r\in[t,T]$. This running maximum of a Lipschitz function is Lipschitz and nonincreasing. It is locally constant wherever it strictly exceeds $p_x(t)+A_x(t)$, by continuity and attainment of the maximum at a later time. Hence $v\ge p$, $\partial_t v_x+F_x\le0$ almost everywhere, with equality on $\{v_x>p_x\}$ almost everywhere. At $T$, $v(T)=p(T)=\mathbf1$. These are exactly \eqref{eq:obstacle} and its terminal condition.

\emph{Verification and uniqueness.} Take any absolutely continuous solution, use its normal value until a natural exit or a request, extend it by the passive values in $\PP,\U,\Off$, and set its cemetery value to zero. The controlled jump-process Dynkin formula gives a nonpositive drift in normal mode for every predictable operating action and zero drift in each passive mode. The value jump due to a request is $p_x-v_x\le0$. Bounded rates and values justify taking expectations up to $T$; the terminal payoff is $\mathbf1_{\{\zeta>T\}}$. The candidate therefore bounds every admissible survival probability from above.

Choose a measurable maximizing action in $F$, breaking ties in a fixed order, and evaluate it at the pre-jump state while operating. Run that feedback provisionally without a request. Submit at its first contact $v_{X_s}(s)=p_{X_s}(s)$ while still alive and normal. The contact sets are closed in time for each physical state. Testing for contact on each successive holding interval, using the observed post-jump state at its left endpoint, defines a stopping time. If authority is lost or death occurs first, no request is sent. Up to contact the chosen drift vanishes almost everywhere, and a request at contact has zero value jump. The expectation identity now gives equality. Thus the candidate equals $V_{\N}$, the policy attains it and any absolutely continuous solution has the same value.
\end{paperproof}

Permanent protection is a feasible warning-based policy. Its normal-mode value satisfies
\[
 \partial_t V_{\rm prot}+\mathcal L_{\Prot}[V_{\rm prot},V_{\U}]=0,\qquad
 V_{\rm prot}(T)=1 .
\]
Given the operator's observed history $\mathcal H_t$ while alive and normal, write $p_z=\Prb(Z_t=z\mid\mathcal H_t)$ under the policy used up to $t$ and $x_z=(c,g,z,w)$. The optimal survival probability under that information satisfies
\begin{equation}
 \sum_z p_z V_{\rm prot}(t,x_z)\ \le\ V_{\rm obs}(\mathcal H_t)\
 \le\ \sum_z p_z V_{\N}(t,x_z).
 \label{eq:info-bounds}
\end{equation}
The first inequality evaluates a feasible policy. The second follows by revealing the latent stress to the operator at all future decisions.

\paragraph{Shutdown as a hitting event.}
Survival and successful shutdown are different payoffs for the same dynamics. Let $C_h(t,x)$ denote the probability of reaching $\Off$ alive by $T$, starting in $h\in\{\PP,\U,\Off\}$. The boundary data are $C_{\Off}\equiv1$ and $C_{\U}(T)=C_{\PP}(T)=0$. First-jump conditioning gives
\begin{align}
 0&=(\partial_t+Q_F)C_{\U}-f_U C_{\U}+\xi(1-C_{\U}),\nonumber\\
 0&=(\partial_t+Q_F)C_{\PP}-f_P C_{\PP}
       +\mu(1-C_{\PP})+\nu(C_{\U}-C_{\PP}).
 \label{eq:completion}
\end{align}
An executed order earns the completion payoff immediately. For survival, the same transition earns $V_{\Off}(t,x)$ because background risk continues until $T$.

\subsection{Forward evolution and calendar policies}\label{sec:forward}
Let $m_{\N},m_{\U},m_{\Off}$ be column vectors of live-state probabilities, measured from the initial population in 2027. Write $D[r]=\operatorname{diag}(r)$ for a vector of rates. Let $p_0$ be the initial distribution of $x$ in Section~\ref{sec:model}. Until launch only environmental transitions and background extinction occur. Hence
\[
 m_{\N}(t_A)=\exp\!\big[t_A(Q_F^{\mathsf T}-D[b])\big]p_0,\qquad
 m_{\U}(t_A)=m_{\Off}(t_A)=0 .
\]
When $t_A=0$ the predeployment propagator is the identity and the full initial population reaches launch. After launch the calendar policies share an expansion phase up to the intervention, which may take place at launch itself. Up to a deterministic intervention date $\sigma$, their forward equations are
\begin{align}
 \dot m_{\N}&=Q_{\Exp}^{\mathsf T}m_{\N}-D[f_{\Exp}+\ell_{\Exp}]m_{\N},\nonumber\\
 \dot m_{\U}&=Q_F^{\mathsf T}m_{\U}-D[f_U+\xi]m_{\U}+D[\ell_{\Exp}]m_{\N},\nonumber\\
 \dot m_{\Off}&=Q_F^{\mathsf T}m_{\Off}-D[b]m_{\Off}+\xi m_{\U}.
 \label{eq:mass}
\end{align}
Here $D[f_U+\xi]=D[f_U]+\xi\,\mathrm{Id}$. A shutdown request transfers the entire remaining normal mass to pending at $\sigma$. An ideal stop transfers that mass directly to off. Permanent protection changes its subsequent operating rule. Each intervention retains the mass already locked or off. If $W$ denotes the post-decision value on the normal mass, the survival probability from 2027 is
\begin{equation}
 S(\sigma;W)=m_{\N}(\sigma)^{\mathsf T}W(\sigma)
        +m_{\U}(\sigma)^{\mathsf T}V_{\U}(\sigma)
        +m_{\Off}(\sigma)^{\mathsf T}V_{\Off}(\sigma).
 \label{eq:pairing}
\end{equation}
We denote the three choices $W=V_{\PP},V_{\Off},V_{\rm prot}$ by $S_{\rm req},S_{\rm inst},S_{\rm prot}$, respectively. Their common history makes these policies comparable even when command authority has already failed on some paths. An always-off scenario follows background risk starting in 2027.

For a fixed policy and target $p$, its latest feasible intervention date on a finite calendar $\mathcal C$ is
\[
  \sigma_p=\max\{\sigma\in\mathcal C:S(\sigma;W)\ge p\},
\]
provided the set is nonempty. This definition permits disconnected sets of feasible dates. In the optimal stopping problem~\eqref{eq:obstacle}, by comparison, the request time may depend on the observed path.

\subsection{The Bellman rule on a decision grid}
The experiments implement the control problem on a grid $t_i=t_A+i\delta$. For clarity, write $\mathcal L_{a,i}$ for $\mathcal L_a$ with its rates evaluated at the step midpoint. Superscripts $i$ denote values in the discrete model. Its one-step Bellman recursion is
\begin{align}
 H_{a,i}&=V_{\N}^{i+1}
      +\delta\,\mathcal L_{a,i}[V_{\N}^{i+1},V_{\U}^{i+1}],\nonumber\\
 V_{\N}^{i}&=\max\{H_{\Exp,i},H_{\Prot,i},V_{\PP}^{i}\}.
 \label{eq:bellman}
\end{align}
The maximum is statewise. A request at $t_i$ uses $V_{\PP}^{i}$ because the command enters the queue immediately and can execute or fail during this step. The full-information decision rule bounds every warning-based rule with the same actions and transition steps from above. Appendix~\ref{sec:numerics} reports the numerical refinement checks.

\section{Recoverability and the cost of intervention}\label{sec:results}
\subsection{A short-horizon criterion}
\begin{definition}[State-matched survival deficit]\label{def:deficit}
\normalfont For a live state $(x,h)$ define
\begin{equation}
D_h(t,x)=V_{\Off}(t,x)-V_h(t,x),\qquad \mathcal R(t)=\{(x,h):D_h(t,x)>0\}.
\label{eq:set}
\end{equation}
A state in $\mathcal R(t)$ cannot attain the survival probability of an already switched-off system in the same physical and environmental state at time $t$.
\end{definition}
A locked system can survive to $T$, and a system with functioning commands can belong to $\mathcal R(t)$. The following local criterion uses the optimal full-information value of \eqref{eq:obstacle}.

\begin{proposition}[Short-horizon deficit]\label{prop:terminal}
Fix a normal state $x=(c,g,z,w)$ and the admissible controls of Section~\ref{sec:control}. For $a\in\{\Exp,\Prot,\PP\}$ write $f_a(s,x)$ for the killing intensity while operating under $a$ or immediately after a request. Use the left limits at $T$ and put
\[
 m(x)=\min_{a\in\{\Exp,\Prot,\PP\}} f_a(T-,x),\qquad \gamma(x)=m(x)-b_z .
\]
Suppose that, for $T-\tau_0\le s<T$, $|f_a(s,x)-f_a(T-,x)|\le L(T-s)$ for these three choices. Under the uniform rate bounds $H,R$ from Section~\ref{sec:control}, for $0<\tau\le\tau_0$ with $T-\tau\ge t_A$,
\begin{equation}
 \left|D_{\N}(T-\tau,x)-\tau\gamma(x)\right|
              \le \big(L/2+HR\big)\tau^2 .
 \label{eq:terminal-deficit}
\end{equation}
In particular, $\gamma(x)>0$ implies $(x,\N)\in\mathcal R(T-\tau)$ for every sufficiently small positive $\tau$. The conclusion applies even to the full-information controller.
\end{proposition}

\begin{paperproof}
Set $t=T-\tau$. Let $J$ be the first natural jump after $t$, counting physical transitions, spontaneous mode changes and killing. Submission is a controlled change of mode and does not count as a natural jump. Under any policy, $\Prb^\pi(J\le s)\le R(s-t)$. Let $Y_s$ be the predictable killing intensity on live paths, extended by zero after death. The compensator of the single death event gives
\[
 \Prb^\pi_{t,x,\N}(\zeta\le T)=\int_t^T \mathbb E^\pi_{t,x,\N}[Y_s]\,\mathrm ds .
\]
On $\{J>s\}$, the state is still $x$ and the current mode is normal or pending. Irrespective of earlier action changes or submission, $Y_s\ge m(x)-L(T-s)$. On paths with a natural jump, $0\le Y_s\le H$. Since $m(x)\le H$, for every policy and almost every $s$,
\[
 \mathbb E^\pi[Y_s]\ge m(x)-L(T-s)-HR(s-t).
\]
For one feasible policy the reverse bound $\mathbb E^\pi[Y_s]\le m(x)+L(T-s)+HR(s-t)$ holds. Choose a minimizer of the three terminal rates, hold that action while normal, or submit at $t$ if the minimizer is $\PP$. On $\{J>s\}$ this selects the minimizing mode and action throughout the interval. Integrating the two bounds and taking the infimum of extinction probability gives
\[
 \big|1-V_{\N}(t,x)-\tau m(x)\big|\le (L+HR)\tau^2/2 .
\]
Starting off, the intensity stays $b_z$ until a natural jump, and its subsequent difference from $b_z$ is at most $H$. Thus $|1-V_{\Off}(t,x)-\tau b_z|\le HR\tau^2/2$. Subtraction yields \eqref{eq:terminal-deficit}. For $\gamma(x)>0$, any $\tau$ in the stated time window with $(L/2+HR)\tau<\gamma(x)$ gives strict positivity.
\end{paperproof}

Under the same transition and rate bounds, left limits at $T$ suffice for the first-order sign criterion. With
$\omega_x(\tau)=\max_a\sup_{T-\tau\le s<T}|f_a(s,x)-f_a(T-,x)|$,
the same argument bounds the remainder by $\tau\omega_x(\tau)+HR\tau^2=o(\tau)$. If $\gamma(x)=0$, this first-order comparison alone gives no sign.

\begin{corollary}[Positive residual load without safeguards]\label{cor:load}
If $c>0$, $g=0$, $k>0$ and all available responses leave positive operating load at $T$, then $(x,\N)\in\mathcal R(t)$ for all $t<T$ sufficiently close to $T$.
\end{corollary}
\begin{paperproof}
For $g=0$ the background rate in \eqref{eq:base} equals $b_z$. At $T-$ every feasible response has $d>0$ and $I/J>0$, so \eqref{eq:ai} gives strictly positive AI-induced risk. The minimum over the finite action set still exceeds $b_z$. Apply Proposition~\ref{prop:terminal}.
\end{paperproof}

The criterion bounds the performance of warning-based policies as well, since these policies are feasible under full information. At $\rho=0$, the model has $f_P=b$ and $\nu=0$. By uniqueness in \eqref{eq:back}, $V_{\PP}=V_{\Off}$ in that case. An immediate request attains the benchmark, giving $V_{\N}\ge V_{\Off}$ at any date. Physical lock is irreversible under the separate assumption $\xi=0$.

\subsection{A decomposition of the survival cost of execution}
For $t\le s$ and a column vector $\phi$ on physical states, let
\[
 (K_{t,s}\phi)(x)=
 \mathbb E_{t,x,\PP}\big[\phi(X_s)\,\mathbf 1_{\{\zeta>s,\,H_s=\PP\}}\big],
\]
with zero payoff after death. Starting in $\PP$ there is no return to that mode after execution or failure. Thus $K_{t,s}$ transports values along paths that remain alive and pending throughout $[t,s]$.

\begin{proposition}[Execution cost]\label{prop:execution}
Assume the rate and transition conventions of Section~\ref{sec:control}. In pending and off modes the physical generator is the \emph{same} $Q_F$. Execution and failure preserve the physical state at their jump times. Put
\[
 D_{\PP}=V_{\Off}-V_{\PP},\qquad
 r_{\rm wait}=(f_P-b)V_{\Off},\qquad
 r_{\rm fail}=\nu(V_{\Off}-V_{\U}),
\]
with componentwise products. For each initial pending state and $t\in[t_A,T]$,
\begin{equation}
 D_{\PP}(t)=\int_t^T K_{t,s}\big[r_{\rm wait}(s)+r_{\rm fail}(s)\big]\,\mathrm ds .
 \label{eq:cost-kernel}
\end{equation}
For a deterministic date $\sigma\in[t_A,T]$, compare the two stop protocols under their common expansion law up to the intervention. With $m_{\N}(\sigma)$ evaluated \emph{before} applying the order,
\begin{equation}
 G(\sigma):=S_{\rm inst}(\sigma)-S_{\rm req}(\sigma)
       =m_{\N}(\sigma)^{\mathsf T}D_{\PP}(\sigma).
 \label{eq:calendar}
\end{equation}
\end{proposition}

\begin{paperproof}
Write $A_P(s)=Q_F-D[f_P(s)+\mu(s)+\nu(s)]$. Subtracting the pending equation from the off equation in \eqref{eq:back} gives
\begin{equation}
 \partial_tD_{\PP}+A_P(t)D_{\PP}+r_{\rm wait}+r_{\rm fail}=0,
 \qquad D_{\PP}(T)=0 .
 \label{eq:cost}
\end{equation}
Here the common physical generator permits the difference of the two physical terms to be written as $Q_F D_{\PP}$. Bounded continuous rates give the finite killed-chain evolution
$K_{t,t}=\mathrm{Id}$ and $\partial_s K_{t,s}=K_{t,s}A_P(s)$ by the forward equation in the end time. The product rule therefore yields
\[
 \frac{\mathrm d}{\mathrm ds}\big(K_{t,s}D_{\PP}(s)\big)
       =-K_{t,s}\big(r_{\rm wait}(s)+r_{\rm fail}(s)\big).
\]
Integration from $t$ to $T$ proves \eqref{eq:cost-kernel}, including when generators at distinct times do not commute. Applying \eqref{eq:pairing} twice at the same date cancels the locked and off masses and proves \eqref{eq:calendar}.
\end{paperproof}

The two contributions in \eqref{eq:cost-kernel} are signed. To see the sufficient sign condition, apply the same subtraction and product rule to $V_{\Off}-V_{\U}$. Its terminal value is zero, its generator is $Q_F-D[f_U+\xi]$, and its source is $(f_U-b)V_{\Off}$. A killed transition kernel has nonnegative entries. Consequently $f_U\ge b$ at every reachable state and remaining time implies $V_{\Off}\ge V_{\U}$. If also $f_P\ge b$, both sources in \eqref{eq:cost-kernel} are nonnegative. With distinct off and pending physical generators $Q_O,Q_P$, the source in \eqref{eq:cost} acquires the additional term $(Q_O-Q_P)V_{\Off}$.

For an observation-triggered request the averaging law changes. Let $\theta$ be a stopping time under a common pre-intervention expansion rule, with $\theta=\infty$ if no trigger occurs. Suppose that both protocols follow the same policy on paths with no trigger by $T$. Conditional on a trigger, the two protocols differ only for a live, normal system. By conditioning at $\theta$, their survival difference is
\[
 \mathbb E^{0}\!\left[
 \mathbf 1_{\{\theta\le T,\,\zeta^0>\theta,\,H^0_\theta=\N\}}\,
 D_{\PP}(\theta,X^0_\theta)\right].
\]
The superscript $0$ denotes the common expansion process before applying the order, including any natural jump that triggered it. The integrand is defined as zero outside the indicated event. For a fixed $\theta=\sigma$ this expression reduces to \eqref{eq:calendar}.

\section{Numerical experiments}\label{sec:experiments}

We hold the initial population and terminal date fixed and change the date at which capacity installation and operating decisions become possible. Table~\ref{tab:early-cal-deadlines} reports the last intervention month for each combination of oversight growth and residual operating load. Sections~\ref{sec:early-terminal} and~\ref{sec:early-cost} test the two analytical propositions. Section~\ref{sec:early-rl} compares policies trained with immediate and delayed access to operational control. Additional experiments for a January 2041 launch appear in Appendix~\ref{sec:legacy}.

\subsection{Intervention dates from an early launch}\label{sec:early-cal}
We start with the January 2027 population and fix the endpoint at the end of 2100. January 2028 is the primary launch date and January 2027 provides a second early-launch scenario. Each launch starts the proficiency trajectories from the same initial scores. A change in the launch year also changes the remaining exposure time, so we recompute the transition rates, live-state distribution and survival values. In these calendar experiments the operator follows rapid expansion until the specified month and can intervene as early as launch.

\begin{table}[htbp]\centering
\caption{Survival through the end of 2100 (\%) under slower oversight growth, $\eta_J=0.05$, and full load while a request is pending. The nine-year review occurs in January 2036 or January 2037. The instant stop acts on systems still accepting commands.}\label{tab:early-cal-outcomes}
\small\begin{tabular}{@{}lrrrrrr@{}}\toprule
 & \multicolumn{2}{c}{At launch} & \multicolumn{3}{c}{Nine years after launch} & Expand to\\
\cmidrule(lr){2-3}\cmidrule(lr){4-6}
Launch & Request & Protect & Request & Instant & Protect & horizon\\\midrule
Jan.\ 2028 & 91.63 & 94.18 & 82.26 & 87.02 & 88.85 & 59.29\\
Jan.\ 2027 & 91.63 & 94.24 & 82.21 & 86.99 & 88.88 & 59.10\\
\bottomrule\end{tabular}
\end{table}

The always-off cohort has survival 91.62654\% under the two-state background hazard. A request at launch yields the same value in the continuous model because installed capacity is initially zero and stays frozen once the request is submitted. The choice of launch date matters for continued operation. With a 2028 launch and slow oversight, nine years of rapid expansion followed by a request yields 82.26\% survival. The same history followed by protection yields 88.85\% (Table~\ref{tab:early-cal-outcomes}).

\begin{table}[htbp]\centering
\caption{Last intervention month reaching the 90\% target for the original cohort. The first three policies vary the fraction $\rho$ of capacity operating after a stop request. All comparisons use $\eta_I=0.10$, $k=0.004$, $\nu_0=0.04$ and zero rescue.}\label{tab:early-cal-deadlines}
\small\begin{tabular}{@{}lcrrrrr@{}}\toprule
& & \multicolumn{3}{c}{Request with residual load} & Instant & Permanent\\
\cmidrule(lr){3-5}
Launch & $\eta_J$ & $1$ & $0.50$ & $0.25$ & stop & protection\\\midrule
2028 & 0.05 & Aug 2031 & Apr 2033 & Oct 2033 & Dec 2033 & Feb 2036\\
     & 0.10 & Apr 2033 & Feb 2035 & Jul 2035 & Oct 2035 & Feb 2040\\
     & 0.15 & Nov 2034 & Nov 2036 & May 2037 & Sep 2037 & Feb 2045\\
\addlinespace
2027 & 0.05 & Aug 2030 & Apr 2032 & Sep 2032 & Dec 2032 & Feb 2035\\
     & 0.10 & Apr 2032 & Jan 2034 & Jul 2034 & Oct 2034 & Feb 2039\\
     & 0.15 & Nov 2033 & Oct 2035 & Apr 2036 & Sep 2036 & Feb 2044\\
\bottomrule\end{tabular}
\end{table}

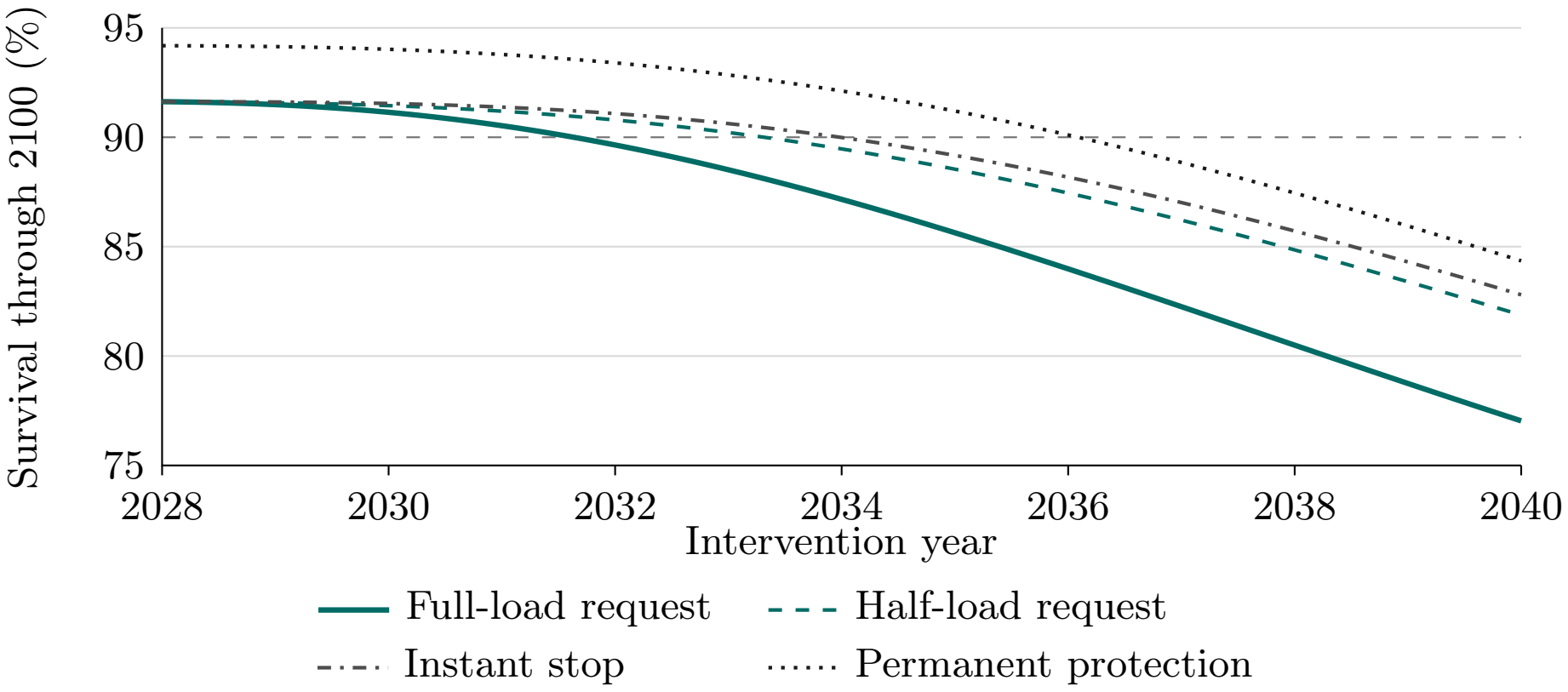
\begin{figure}[htbp]\centering
\begin{tikzpicture}[x=0.88cm,y=0.17cm,font=\footnotesize]
\draw[black!15] (0,0) -- (12,0);
\node[left] at (0,0) {75};
\draw[black!15] (0,5) -- (12,5);
\node[left] at (0,5) {80};
\draw[black!15] (0,10) -- (12,10);
\node[left] at (0,10) {85};
\draw[black!55,dashed] (0,15) -- (12,15);
\node[left] at (0,15) {90};
\draw[black!15] (0,20) -- (12,20);
\node[left] at (0,20) {95};
\draw ( 0,0) -- ++(0,-0.45);
\node[below] at (0,-0.45) {2028};
\draw ( 2,0) -- ++(0,-0.45);
\node[below] at (2,-0.45) {2030};
\draw ( 4,0) -- ++(0,-0.45);
\node[below] at (4,-0.45) {2032};
\draw ( 6,0) -- ++(0,-0.45);
\node[below] at (6,-0.45) {2034};
\draw ( 8,0) -- ++(0,-0.45);
\node[below] at (8,-0.45) {2036};
\draw ( 10,0) -- ++(0,-0.45);
\node[below] at (10,-0.45) {2038};
\draw ( 12,0) -- ++(0,-0.45);
\node[below] at (12,-0.45) {2040};
\draw (0,20) -- (0,0) -- (12,0);
\node[rotate=90] at (-1.20,10) {Survival through 2100 (\%)};
\node at (6,-3.6) {Intervention year};
\draw[accent,very thick,solid] plot coordinates {(0.0000,16.62652) (0.0833,16.62165) (0.1667,16.61582) (0.2500,16.60896) (0.3333,16.60101) (0.4167,16.59191) (0.5000,16.58161) (0.5833,16.57004) (0.6667,16.55717) (0.7500,16.54293) (0.8333,16.52729) (0.9167,16.51021) (1.0000,16.49163) (1.0833,16.47152) (1.1667,16.44985) (1.2500,16.42657) (1.3333,16.40167) (1.4167,16.37510) (1.5000,16.34685) (1.5833,16.31687) (1.6667,16.28516) (1.7500,16.25169) (1.8333,16.21643) (1.9167,16.17938) (2.0000,16.14051) (2.0833,16.09980) (2.1667,16.05726) (2.2500,16.01285) (2.3333,15.96659) (2.4167,15.91845) (2.5000,15.86843) (2.5833,15.81652) (2.6667,15.76273) (2.7500,15.70705) (2.8333,15.64948) (2.9167,15.59001) (3.0000,15.52866) (3.0833,15.46542) (3.1667,15.40030) (3.2500,15.33330) (3.3333,15.26444) (3.4167,15.19371) (3.5000,15.12113) (3.5833,15.04671) (3.6667,14.97046) (3.7500,14.89238) (3.8333,14.81250) (3.9167,14.73083) (4.0000,14.64738) (4.0833,14.56217) (4.1667,14.47521) (4.2500,14.38652) (4.3333,14.29611) (4.4167,14.20402) (4.5000,14.11025) (4.5833,14.01483) (4.6667,13.91777) (4.7500,13.81911) (4.8333,13.71885) (4.9167,13.61702) (5.0000,13.51365) (5.0833,13.40876) (5.1667,13.30238) (5.2500,13.19451) (5.3333,13.08520) (5.4167,12.97447) (5.5000,12.86234) (5.5833,12.74884) (5.6667,12.63399) (5.7500,12.51782) (5.8333,12.40036) (5.9167,12.28163) (6.0000,12.16167) (6.0833,12.04049) (6.1667,11.91814) (6.2500,11.79463) (6.3333,11.66999) (6.4167,11.54425) (6.5000,11.41744) (6.5833,11.28960) (6.6667,11.16074) (6.7500,11.03089) (6.8333,10.90009) (6.9167,10.76836) (7.0000,10.63573) (7.0833,10.50224) (7.1667,10.36790) (7.2500,10.23275) (7.3333,10.09682) (7.4167,9.96013) (7.5000,9.82271) (7.5833,9.68460) (7.6667,9.54582) (7.7500,9.40639) (7.8333,9.26636) (7.9167,9.12573) (8.0000,8.98455) (8.0833,8.84284) (8.1667,8.70063) (8.2500,8.55794) (8.3333,8.41480) (8.4167,8.27124) (8.5000,8.12729) (8.5833,7.98297) (8.6667,7.83831) (8.7500,7.69333) (8.8333,7.54806) (8.9167,7.40253) (9.0000,7.25676) (9.0833,7.11077) (9.1667,6.96460) (9.2500,6.81826) (9.3333,6.67177) (9.4167,6.52518) (9.5000,6.37849) (9.5833,6.23173) (9.6667,6.08492) (9.7500,5.93809) (9.8333,5.79125) (9.9167,5.64444) (10.0000,5.49767) (10.0833,5.35096) (10.1667,5.20434) (10.2500,5.05782) (10.3333,4.91143) (10.4167,4.76519) (10.5000,4.61911) (10.5833,4.47321) (10.6667,4.32752) (10.7500,4.18205) (10.8333,4.03682) (10.9167,3.89186) (11.0000,3.74717) (11.0833,3.60277) (11.1667,3.45869) (11.2500,3.31493) (11.3333,3.17152) (11.4167,3.02847) (11.5000,2.88579) (11.5833,2.74351) (11.6667,2.60163) (11.7500,2.46017) (11.8333,2.31915) (11.9167,2.17858) (12.0000,2.03847)};
\draw[accent,thick,dashed] plot coordinates {(0.0000,16.62652) (0.0833,16.62474) (0.1667,16.62263) (0.2500,16.62015) (0.3333,16.61729) (0.4167,16.61402) (0.5000,16.61032) (0.5833,16.60617) (0.6667,16.60155) (0.7500,16.59644) (0.8333,16.59080) (0.9167,16.58462) (1.0000,16.57789) (1.0833,16.57056) (1.1667,16.56263) (1.2500,16.55407) (1.3333,16.54485) (1.4167,16.53496) (1.5000,16.52438) (1.5833,16.51308) (1.6667,16.50104) (1.7500,16.48825) (1.8333,16.47467) (1.9167,16.46029) (2.0000,16.44510) (2.0833,16.42906) (2.1667,16.41216) (2.2500,16.39439) (2.3333,16.37572) (2.4167,16.35614) (2.5000,16.33562) (2.5833,16.31415) (2.6667,16.29172) (2.7500,16.26830) (2.8333,16.24388) (2.9167,16.21845) (3.0000,16.19198) (3.0833,16.16448) (3.1667,16.13591) (3.2500,16.10627) (3.3333,16.07554) (3.4167,16.04372) (3.5000,16.01078) (3.5833,15.97673) (3.6667,15.94153) (3.7500,15.90520) (3.8333,15.86771) (3.9167,15.82906) (4.0000,15.78923) (4.0833,15.74822) (4.1667,15.70603) (4.2500,15.66263) (4.3333,15.61804) (4.4167,15.57223) (4.5000,15.52521) (4.5833,15.47696) (4.6667,15.42749) (4.7500,15.37679) (4.8333,15.32486) (4.9167,15.27169) (5.0000,15.21728) (5.0833,15.16163) (5.1667,15.10473) (5.2500,15.04659) (5.3333,14.98720) (5.4167,14.92657) (5.5000,14.86469) (5.5833,14.80157) (5.6667,14.73720) (5.7500,14.67160) (5.8333,14.60475) (5.9167,14.53667) (6.0000,14.46736) (6.0833,14.39681) (6.1667,14.32504) (6.2500,14.25205) (6.3333,14.17785) (6.4167,14.10243) (6.5000,14.02581) (6.5833,13.94799) (6.6667,13.86898) (6.7500,13.78879) (6.8333,13.70742) (6.9167,13.62488) (7.0000,13.54118) (7.0833,13.45633) (7.1667,13.37034) (7.2500,13.28321) (7.3333,13.19496) (7.4167,13.10559) (7.5000,13.01513) (7.5833,12.92357) (7.6667,12.83093) (7.7500,12.73721) (7.8333,12.64244) (7.9167,12.54663) (8.0000,12.44978) (8.0833,12.35191) (8.1667,12.25303) (8.2500,12.15315) (8.3333,12.05229) (8.4167,11.95047) (8.5000,11.84769) (8.5833,11.74396) (8.6667,11.63931) (8.7500,11.53375) (8.8333,11.42729) (8.9167,11.31995) (9.0000,11.21174) (9.0833,11.10268) (9.1667,10.99278) (9.2500,10.88206) (9.3333,10.77054) (9.4167,10.65822) (9.5000,10.54513) (9.5833,10.43129) (9.6667,10.31670) (9.7500,10.20138) (9.8333,10.08536) (9.9167,9.96864) (10.0000,9.85125) (10.0833,9.73320) (10.1667,9.61451) (10.2500,9.49520) (10.3333,9.37527) (10.4167,9.25475) (10.5000,9.13366) (10.5833,9.01202) (10.6667,8.88983) (10.7500,8.76712) (10.8333,8.64390) (10.9167,8.52020) (11.0000,8.39602) (11.0833,8.27139) (11.1667,8.14632) (11.2500,8.02083) (11.3333,7.89494) (11.4167,7.76867) (11.5000,7.64202) (11.5833,7.51502) (11.6667,7.38769) (11.7500,7.26004) (11.8333,7.13209) (11.9167,7.00385) (12.0000,6.87535)};
\draw[black!70,thick,dash dot] plot coordinates {(0.0000,16.62652) (0.0833,16.62645) (0.1667,16.62624) (0.2500,16.62586) (0.3333,16.62530) (0.4167,16.62453) (0.5000,16.62354) (0.5833,16.62231) (0.6667,16.62081) (0.7500,16.61903) (0.8333,16.61694) (0.9167,16.61452) (1.0000,16.61174) (1.0833,16.60860) (1.1667,16.60505) (1.2500,16.60108) (1.3333,16.59666) (1.4167,16.59177) (1.5000,16.58639) (1.5833,16.58049) (1.6667,16.57404) (1.7500,16.56703) (1.8333,16.55943) (1.9167,16.55121) (2.0000,16.54236) (2.0833,16.53284) (2.1667,16.52264) (2.2500,16.51173) (2.3333,16.50008) (2.4167,16.48769) (2.5000,16.47451) (2.5833,16.46054) (2.6667,16.44575) (2.7500,16.43011) (2.8333,16.41362) (2.9167,16.39624) (3.0000,16.37795) (3.0833,16.35875) (3.1667,16.33860) (3.2500,16.31748) (3.3333,16.29539) (3.4167,16.27230) (3.5000,16.24820) (3.5833,16.22307) (3.6667,16.19688) (3.7500,16.16963) (3.8333,16.14131) (3.9167,16.11188) (4.0000,16.08135) (4.0833,16.04970) (4.1667,16.01691) (4.2500,15.98298) (4.3333,15.94788) (4.4167,15.91162) (4.5000,15.87417) (4.5833,15.83553) (4.6667,15.79568) (4.7500,15.75463) (4.8333,15.71236) (4.9167,15.66886) (5.0000,15.62412) (5.0833,15.57815) (5.1667,15.53092) (5.2500,15.48244) (5.3333,15.43271) (5.4167,15.38171) (5.5000,15.32944) (5.5833,15.27591) (5.6667,15.22110) (5.7500,15.16501) (5.8333,15.10765) (5.9167,15.04901) (6.0000,14.98909) (6.0833,14.92789) (6.1667,14.86542) (6.2500,14.80166) (6.3333,14.73663) (6.4167,14.67033) (6.5000,14.60276) (6.5833,14.53391) (6.6667,14.46380) (6.7500,14.39244) (6.8333,14.31981) (6.9167,14.24593) (7.0000,14.17081) (7.0833,14.09445) (7.1667,14.01685) (7.2500,13.93803) (7.3333,13.85799) (7.4167,13.77674) (7.5000,13.69428) (7.5833,13.61062) (7.6667,13.52578) (7.7500,13.43976) (7.8333,13.35258) (7.9167,13.26424) (8.0000,13.17474) (8.0833,13.08412) (8.1667,12.99236) (8.2500,12.89950) (8.3333,12.80553) (8.4167,12.71047) (8.5000,12.61433) (8.5833,12.51712) (8.6667,12.41887) (8.7500,12.31957) (8.8333,12.21925) (8.9167,12.11792) (9.0000,12.01559) (9.0833,11.91228) (9.1667,11.80799) (9.2500,11.70276) (9.3333,11.59658) (9.4167,11.48948) (9.5000,11.38147) (9.5833,11.27257) (9.6667,11.16279) (9.7500,11.05215) (9.8333,10.94067) (9.9167,10.82835) (10.0000,10.71523) (10.0833,10.60130) (10.1667,10.48660) (10.2500,10.37114) (10.3333,10.25493) (10.4167,10.13799) (10.5000,10.02034) (10.5833,9.90200) (10.6667,9.78298) (10.7500,9.66330) (10.8333,9.54298) (10.9167,9.42204) (11.0000,9.30049) (11.0833,9.17835) (11.1667,9.05564) (11.2500,8.93237) (11.3333,8.80857) (11.4167,8.68425) (11.5000,8.55944) (11.5833,8.43413) (11.6667,8.30837) (11.7500,8.18215) (11.8333,8.05551) (11.9167,7.92845) (12.0000,7.80100)};
\draw[black!90,thick,dotted] plot coordinates {(0.0000,19.18457) (0.0833,19.18337) (0.1667,19.18182) (0.2500,19.17989) (0.3333,19.17758) (0.4167,19.17486) (0.5000,19.17171) (0.5833,19.16812) (0.6667,19.16407) (0.7500,19.15954) (0.8333,19.15451) (0.9167,19.14896) (1.0000,19.14286) (1.0833,19.13621) (1.1667,19.12898) (1.2500,19.12115) (1.3333,19.11270) (1.4167,19.10362) (1.5000,19.09387) (1.5833,19.08344) (1.6667,19.07231) (1.7500,19.06046) (1.8333,19.04787) (1.9167,19.03452) (2.0000,19.02039) (2.0833,19.00546) (2.1667,18.98972) (2.2500,18.97313) (2.3333,18.95569) (2.4167,18.93737) (2.5000,18.91816) (2.5833,18.89804) (2.6667,18.87699) (2.7500,18.85499) (2.8333,18.83202) (2.9167,18.80808) (3.0000,18.78313) (3.0833,18.75718) (3.1667,18.73019) (3.2500,18.70216) (3.3333,18.67306) (3.4167,18.64289) (3.5000,18.61164) (3.5833,18.57927) (3.6667,18.54580) (3.7500,18.51119) (3.8333,18.47545) (3.9167,18.43855) (4.0000,18.40048) (4.0833,18.36125) (4.1667,18.32082) (4.2500,18.27920) (4.3333,18.23637) (4.4167,18.19233) (4.5000,18.14707) (4.5833,18.10058) (4.6667,18.05285) (4.7500,18.00387) (4.8333,17.95364) (4.9167,17.90216) (5.0000,17.84941) (5.0833,17.79539) (5.1667,17.74011) (5.2500,17.68354) (5.3333,17.62570) (5.4167,17.56657) (5.5000,17.50616) (5.5833,17.44447) (5.6667,17.38148) (5.7500,17.31721) (5.8333,17.25165) (5.9167,17.18480) (6.0000,17.11666) (6.0833,17.04723) (6.1667,16.97652) (6.2500,16.90452) (6.3333,16.83125) (6.4167,16.75669) (6.5000,16.68086) (6.5833,16.60376) (6.6667,16.52540) (6.7500,16.44577) (6.8333,16.36489) (6.9167,16.28276) (7.0000,16.19938) (7.0833,16.11477) (7.1667,16.02892) (7.2500,15.94186) (7.3333,15.85357) (7.4167,15.76408) (7.5000,15.67340) (7.5833,15.58152) (7.6667,15.48846) (7.7500,15.39423) (7.8333,15.29885) (7.9167,15.20231) (8.0000,15.10463) (8.0833,15.00583) (8.1667,14.90591) (8.2500,14.80488) (8.3333,14.70276) (8.4167,14.59957) (8.5000,14.49530) (8.5833,14.38998) (8.6667,14.28362) (8.7500,14.17623) (8.8333,14.06782) (8.9167,13.95842) (9.0000,13.84803) (9.0833,13.73667) (9.1667,13.62435) (9.2500,13.51109) (9.3333,13.39691) (9.4167,13.28181) (9.5000,13.16582) (9.5833,13.04895) (9.6667,12.93121) (9.7500,12.81263) (9.8333,12.69322) (9.9167,12.57299) (10.0000,12.45196) (10.0833,12.33015) (10.1667,12.20758) (10.2500,12.08426) (10.3333,11.96020) (10.4167,11.83544) (10.5000,11.70997) (10.5833,11.58383) (10.6667,11.45703) (10.7500,11.32958) (10.8333,11.20151) (10.9167,11.07283) (11.0000,10.94355) (11.0833,10.81371) (11.1667,10.68330) (11.2500,10.55236) (11.3333,10.42090) (11.4167,10.28894) (11.5000,10.15649) (11.5833,10.02358) (11.6667,9.89022) (11.7500,9.75643) (11.8333,9.62222) (11.9167,9.48762) (12.0000,9.35264)};
\end{tikzpicture}\\[-1pt]
{\footnotesize\begin{tabular}{@{}ll@{}}\tikz[baseline=-2pt]{\draw[accent,very thick,solid] (0,0)--(0.55,0);} Full-load request & \tikz[baseline=-2pt]{\draw[accent,thick,dashed] (0,0)--(0.55,0);} Half-load request\\\tikz[baseline=-2pt]{\draw[black!70,thick,dash dot] (0,0)--(0.55,0);} Instant stop & \tikz[baseline=-2pt]{\draw[black!90,thick,dotted] (0,0)--(0.55,0);} Permanent protection\end{tabular}}
\caption{Interventions during the first twelve years after the January 2028 launch under slow oversight. Each point gives survival through the same terminal date when rapid expansion ends at the indicated month. The horizontal dashed line is the 90\% target. The archive gives every month through the horizon.}\label{fig:early-cal}
\end{figure}

For the primary launch, a full-load request after rapid expansion meets the 90\% target in August 2031 with survival 90.0467\%. In September the value is 89.9705\%. Cutting the pending load by half extends the last feasible month to April 2033, twenty months later (Figure~\ref{fig:early-cal}). Across the two launch years, three oversight growth rates and three loads, the last feasible month for each policy in Table~\ref{tab:early-cal-deadlines} agrees at 96 and 192 steps per year. The survival entries underlying Table~\ref{tab:early-cal-outcomes} change by less than 0.002 percentage points between these grids.

\smallhead{Statewise margins under the primary launch}
For the nominal January 2028 deployment, we also compute the full-information normal-mode margin $V_{\N}-V_{\Off}$ at each of the 64 physical states. With a tolerance of $10^{-5}$ in probability, all 64 margins are positive in January 2037. Eight are negative in January 2090 on each of the 96-, 192- and 384-step-per-year grids. These eight have no safeguards and capacity $c\in\{2,3\}$. Under rapid expansion their combined live normal mass in January 2090 is 0.382\% of the original cohort on the 192-step grid. For $(c,g,z,w)=(3,0,1,1)$ the margin changes from $+1.4495$ percentage points in 2037 to $-0.4529$ points in 2090 on that grid. The largest change over either snapshot on refining from 192 to 384 steps per year is $7.64\times10^{-7}$ in probability. These numerical classifications concern fixed dates on decision grids. Proposition~\ref{prop:terminal} gives the continuous-time criterion near the terminal horizon.

\subsection{Terminal approximation under early deployment}\label{sec:early-terminal}
For each deployment year we solve the full-information Bellman recursion over the final $\tau=2^{-j}$ years, $j=0,\ldots,6$, with the terminal boundary fixed at January 2101. In extinction-probability coordinates, the terminal value is zero. This permits evaluation of the small deficit without subtracting two survival probabilities close to one. Write
\[
E(\tau)=\max_x|\widehat D_{\N}(T-\tau,x)-\tau\gamma(x)|
\]
for the maximum over the 64 physical states with nominal rates and full pending load. With 4,096 steps in each window, $E(1)$ and $E(1/64)$ are $4.1850\times10^{-4}$ and $1.2117\times10^{-7}$ for a 2028 deployment. The corresponding values for 2027 are $4.1886\times10^{-4}$ and $1.2127\times10^{-7}$. Both final halving orders are 1.996. On all seven windows and both calendars, the maximum change from 2,048 to 4,096 steps is below $0.025\%$ of $E(\tau)$. These calculations test the short-horizon expansion in Proposition~\ref{prop:terminal}.

The local guarantee can also be evaluated analytically. Over the final year the elapsed deployment time lies between 72 and 74 years across the two calendars. With $y=\exp[-0.05(t-t_A)]<0.028$ in the nominal model, $r=I/J=(1+4y)/(1+4y^2)$ gives $1<r<1.112$, $|r'|<0.0061$ and $I'<0.000314$ per year. For the available operating rules, $|d'|$ and $|(dr)'|$ are both bounded by $0.0061$ per year at a fixed state. Substitution in \eqref{eq:base}--\eqref{eq:clocks} bounds the killing rate by $H=0.0134$ per year, its time derivative by $L=0.00015$ per year squared and the total natural exit rate by $R=2.40$ per year. Thus $L/2+HR=0.032235$ per year squared suffices in \eqref{eq:terminal-deficit}. At $(c,g,z,w)=(3,0,1,1)$, $\gamma=0.0022$ per year. The bound certifies a positive deficit for $0<\tau<0.0022/0.032235$ years, roughly the final 25 days, in both scenarios.

\subsection{Cost of executing an order after nine years}\label{sec:early-cost}
After nine years of rapid expansion we compare requesting a stop with switching off immediately wherever authority remains. Both inherit the original 2027 cohort, including any earlier deaths or losses of authority. One calculation propagates the two populations forward and subtracts terminal survival. An independent calculation integrates the two sources in \eqref{eq:cost-kernel} using forward occupancy of pending states and backward survival from the off and locked states. We use fourth-order Runge--Kutta integration at 24, 48 and 96 steps per year and composite Simpson quadrature for the sources.

\begin{table}[htbp]\centering
\caption{A request nine years after deployment under slow oversight growth. The first three numeric columns are the two signed contributions and the independently calculated instant-minus-request gap, in percentage points at 96 steps per year. The last column is survival through 2100 after a request, in percent of the original 2027 cohort.}\label{tab:early-cost}
\small\begin{tabular}{@{}llrrrr@{}}\toprule
Deployment / order & Shutdown design & Waiting & Failure & Direct gap & Survival (\%)\\ \midrule
2028 / 2037 & Full load & 0.83041 & 3.92641 & 4.75683 & 82.2572\\
 & Half load & 0.13058 & 0.67292 & 0.80350 & 86.2106\\
 & Full load, $\nu_0=0$ & 1.11124 & 0 & 1.11124 & 85.9028\\
 & Zero load & 0 & 0 & 0 & 87.0141\\ \midrule
2027 / 2036 & Full load & 0.83040 & 3.95574 & 4.78615 & 82.2070\\
 & Half load & 0.13058 & 0.67787 & 0.80845 & 86.1847\\
 & Full load, $\nu_0=0$ & 1.11123 & 0 & 1.11123 & 85.8819\\
 & Zero load & 0 & 0 & 0 & 86.9931\\ \bottomrule
\end{tabular}\end{table}

In the 2028 scenario, failure contributes 3.9264 points to the gap. Eliminating the pending failure transition increases request survival by 3.6456 points because the waiting term rises from 0.8304 to 1.1112 points. The signs also depend on the comparison date and state. For a May 2098 request in the same deployment calendar with fast oversight and quarter load, the cohort gap is $-0.00955$ points. For a system observed alive in state $(3,3,0,0)$ at that date the gap is $-0.02405$ points. Over all fourteen calendar and state-conditional tests, the largest absolute discrepancy between the direct gap and the two sources is below $7.5\times10^{-13}$ in probability on the finest grid. The replication archive includes the individual source integrals and monthly accumulation for the full-load cohort.

\subsection{Reinforcement learning from the first month of deployment}\label{sec:early-rl}
At launch the operator can expand, protect or immediately submit an irrevocable request. The operator then reviews a system that is still in normal mode at the start of each subsequent month. We compare this design with one that requires rapid expansion for nine years before the first review. Under the latter design the first review is in January 2037 for a 2028 launch and January 2036 for a 2027 launch. At each pair of dates we train separate policies for three parameter settings. In the order $(k,\rho,\nu_0)$ these are nominal $(0.004,1,0.04)$, intermediate $(0.009195,0.25,0.02)$ and high risk $(0.016,0.25,0.04)$, with $\eta_J=0.05$ per year and zero rescue throughout.

The terminal reward is one for survival and zero for extinction. The actor observes $(c,g,w)$ and elapsed time since launch. Expansion and requesting have separate linear scores on the eight features $1,c/3,g/3,w,\mathbf 1_{\{c>g\}},\mathbf 1_{\{g=0\}},\mathbf 1_{\{g=3\}},(t-t_A)/60$, with time in years. Protection has score zero. Cross-entropy policy search \cite{mannorcem} uses three seeds, 12 generations per seed, 24 candidates and 144 shared random paths per generation, with six candidates retained for the update. A separate set of 3,072 paths selects among the three final vectors and the three constant-action policies. The simulator samples physical changes and integrates the survival consequences of extinction, loss of authority and submission of an order. Training conditions on systems alive and still in normal mode at the first review. Evaluation weights all paths from the original 2027 cohort, including those already locked at a delayed first review.

\begin{table}[htbp]\centering
\caption{Survival through 2100 as a percentage of the original cohort. Each group of columns holds the first decision date fixed. Protection applies the same protective rule from that date onward. RL denotes the learned monthly policy, trained separately for each scenario and first decision date. The full-information benchmark observes environmental stress and acts on the same monthly grid. All values use eight integration steps per month.}\label{tab:early-rl}
\small\setlength{\tabcolsep}{4pt}\begin{tabular}{@{}llrrrrrr@{}}\toprule
 & & \multicolumn{4}{c}{First decision at deployment} & \multicolumn{2}{c}{After 9 years of expansion}\\
\cmidrule(lr){3-6}\cmidrule(l){7-8}
Launch & Scenario & Protection & Request & RL & Full info. & Protection & RL\\\midrule
2028 & Nominal & 94.1846 & 91.6265 & 94.2343 & 94.3357 & 88.8495 & 88.8520\\
 & Intermediate & 92.5744 & 91.6265 & 92.5866 & 92.6042 & 83.1458 & 83.1458\\
 & High risk & 90.5243 & 91.6265 & 91.6265 & 91.6265 & 77.6169 & 78.9741\\
\midrule
2027 & Nominal & 94.2436 & 91.6265 & 94.2929 & 94.4011 & 88.8797 & 88.8980\\
 & Intermediate & 92.6073 & 91.6265 & 92.6073 & 92.6377 & 83.1498 & 83.1518\\
 & High risk & 90.5244 & 91.6265 & 91.6265 & 91.6265 & 77.5997 & 78.9564\\
\bottomrule\end{tabular}
\end{table}

At the 2028 launch the nominal and intermediate policies initially protect every live system. They subsequently switch between protection and expansion on some paths, and issue no stop requests on reached states. The high-risk policy requests a stop at launch, matching the full-information benchmark on the evaluation grid. At launch $c=g=0$. An immediate request freezes those stocks, and exposure and the pending command-failure rate are both zero. Its survival therefore equals the always-off reference even though verified execution can take time.

The nominal 2028 row answers two questions. First, what does the learned policy gain over the protective rule when each can act at the same time? At launch, survival is 94.2343\% under the learned policy and 94.1846\% under protection, a difference of 0.0497 percentage points. When both first act in January 2037, the corresponding values are 88.8520\% and 88.8495\%, a difference of 0.0025 points.

Second, how much does the first decision date matter? Applying the same protective rule from launch instead of after nine years of mandatory expansion increases survival by 5.3351 points. Comparing the two separately trained policies across those dates gives 5.3823 points. The fixed-rule comparison shows that most of this latter difference is already present with the choice of policy held fixed. Mandatory expansion also changes the states in which the delayed policy begins learning and acting. The differences describe this operating regime and these fitted policies. Refining evaluation from four to eight integration steps per month changes each of the 12 learned survival values by less than 0.0046 percentage points. Independent forward and backward evaluations agree within $4.3\times10^{-15}$ in probability.


\section{Interpretation and scope}
\smallhead{What a survival deficit establishes}
The benchmark in Definition~\ref{def:deficit} starts from the same time and physical state with the system already off. For a live system in normal mode, Proposition~\ref{prop:terminal} gives the first-order deficit as the time remaining, $\tau$, tends to zero. Under its rate bounds and terminal regularity, the sign of a nonzero $\gamma(x)$ determines the sign of $V_{\Off}-V_{\N}$ for all sufficiently small $\tau>0$. If $\gamma(x)>0$, even a controller observing stress falls short of the benchmark. If $\gamma(x)=0$, the sign requires information beyond first order. This comparison concerns attainable survival through $T$. Physical irreversibility of the locked mode is a separate assumption, $\xi=0$.

Consider a system at full capacity and without safeguards in a stressed environment with a warning, $(c,g,z,w)=(3,0,1,1)$. For the two early deployment dates the explicit bound in Section~\ref{sec:early-terminal} guarantees a positive deficit for roughly the final 25 days before $T$. This is a sufficient interval. Determining the first time this state falls below its matched-off benchmark is a different problem. When stress is hidden, \eqref{eq:info-bounds} bounds the operator's value by conditioning on the observed history.

The full-information value also provides a numerical reference for the policies learned in Section~\ref{sec:early-rl}. On a fixed grid the achieved survival of any such policy is a lower bound on the best attainable value with the same observations and decision dates. Its distance from the full-information value combines the value of observing stress with the restrictions of the policy class and the outcome of training. Measuring the value of observing stress alone would require solving the corresponding partially observed control problem.

\smallhead{How to interpret the two costs}
Proposition~\ref{prop:execution} gives an exact decomposition when pending and off modes share a physical generator and both execution and failure preserve the physical state at the jump. At a fixed order date after a common expansion history, \eqref{eq:calendar} weights the statewise difference by the mass still alive and able to accept the order. The waiting term weights the excess killing intensity along pending paths by survival to $T$ from the corresponding off state. The failure term weights each loss of authority by the difference in subsequent survival between the off and locked states. Both terms are signed. In the fast-oversight, quarter-load calendar case in May 2098, the protective benefit during the wait outweighs the expected loss on failure (Section~\ref{sec:early-cost}).

In the January 2028 scenario a full-load request after nine years of expansion sacrifices 4.7568 percentage points of cohort survival relative to immediate execution. The failure term accounts for 3.9264 points of that difference. Eliminating the failure transition increases survival by 3.6456 points because some orders spend more time pending (Table~\ref{tab:early-cost}). Thus the cost attributed to failures under one design and the gain from redesigning the shutdown mechanism are distinct quantities.

\smallhead{Measuring shutdown in a software agent}
Consider an agent that dispatches jobs to a pool of workers. An independent monitor records when the operator sends a stop request, when the dispatcher accepts it ($\sigma$), the number of workers still running, and the time and type of the first verified outcome. In this example acceptance starts the pending period $\PP$. Separate timestamps record transmission delay. Execution ($\Off$) means that the last in-flight task has ended and new work is disabled for this deployment. A verified loss of the authority to stop the workers while they can still execute tasks is a failure ($\U$). A missing acknowledgement alone leaves the outcome unresolved.

For illustration, suppose the dispatcher accepts a request at 10:00:00 and caps an eight-worker pool at four active workers. If the last task ends and the monitor verifies shutdown at 10:00:12, this request contributes 12 seconds of pending observation, one execution and at most 48 worker-seconds of exposure. Integrating the observed worker count during those 12 seconds gives the actual exposure. If observation ends after 12 seconds with the command still pending, the record instead contributes 12 seconds at risk and a right-censored outcome. The numbers here illustrate a logging protocol; the simulations in Section~\ref{sec:experiments} use synthetic annual rates.

Across requests, the counts of verified executions and failures and the time spent pending at each load can inform the cause-specific rates $\mu$ and $\nu$ in \eqref{eq:clocks}, provided exits are classified and censoring is independent of future exits conditional on recorded history. Comparison of alternative caps also requires accounting for incident severity if operators throttle more aggressively in severe incidents. The two survival contributions in Proposition~\ref{prop:execution} additionally depend on the excess hazard during the wait and on survival after execution or failure. Worker logs measure command reliability and exposure. Estimating population survival requires separate evidence on those consequences.

The calendar comparison holds the initial stocks, proficiency scores, growth rates and command technology fixed at each launch. In particular, installed capacity is zero when deployment first becomes possible. This assumption explains why sending an order on the launch date yields the always-off survival value. A system introduced at scale with existing safeguards or inherited exposure would require a different initial distribution. The proficiency scores grow exogenously toward a common ceiling. Rates for a specific deployment, or a probability distribution over deployment dates, would require empirical inputs. The reported percentages describe conditional scenarios.

\section{Conclusion}
An operator can retain a working command channel after the survival level attainable with the system already off has moved beyond reach. Proposition~\ref{prop:terminal} gives a sufficient condition for this deficit near the horizon. Under shared physical dynamics in the pending and off modes and state-preserving command transitions, Proposition~\ref{prop:execution} expresses the cost of an order as the sum of excess exposure during the wait and the change in subsequent survival on failure.

In the synthetic 2028 scenario with slower oversight growth, halving the load after an order moves the last request meeting a 90\% target from August 2031 to April 2033. At a common launch date the trained policy gains 0.05 percentage points over fixed protection. For fixed protection alone, permitting intervention at launch instead of prescribing nine years of expansion gains 5.34 points. A deployment study can test the command mechanism by measuring pending load, time to verified shutdown and loss of authority. Applying the population comparison also requires evidence about the consequences of those events.

\appendix
\section{Later deployment in January 2041}\label{sec:legacy}
This appendix sets $t_A=14$ and keeps the original January 2027 cohort and the terminal boundary at January 2101. The first operational decision can be taken in January 2041. For the experiments requiring nine years of prior rapid expansion, the first review is in January 2050. All dates and numerical values in this appendix refer to that later deployment. The same equations and nominal parameters apply as in the early-deployment experiments.

The calendar outcomes below compare survival to the end of 2100 as an operator varies the date or design of an intervention. We first test the two analytical results directly. The first experiment varies the remaining horizon at a fixed state; the second holds the intervention fixed and computes its survival cost in two ways.

\subsection{Terminal approximation of optimal survival}\label{sec:terminal-test}
Proposition~\ref{prop:terminal} concerns the conditional deficit $D_{\N}=V_{\Off}-V_{\N}$ as the remaining time $\tau=T-t$ tends to zero. A map at a single date can show a deficit even many years before $T$. To test the proposed expansion, we keep $T$ at the start of 2101 and solve the last $\tau=2^{-j}$ years for $j=0,\ldots,6$. We use nominal parameters, full pending load and the full-information Bellman rule, including the option to request a stop. At each of the 64 physical states we compute $\gamma(x)=\min(f_{\Exp},f_{\Prot},f_P)(T-,x)-b_z$ directly from the input rates.

Let $\widehat D_n(\tau,x)$ be the numerical deficit with $n$ equal steps \emph{within each window}. We propagate extinction probabilities from terminal value zero, so that the calculation avoids subtracting two survival probabilities close to one. Define
\[
 E_n(\tau)=\max_x|\widehat D_n(\tau,x)-\tau\gamma(x)|,\qquad
 \Delta(\tau)=\max_x|\widehat D_{4096}(\tau,x)-\widehat D_{2048}(\tau,x)|.
\]
The first quantity tests the expansion. The second measures the change from refining the solver while holding the horizon fixed. Reusing the 192-step grid for the full last year reproduces the archived state deficits to $8.4\times10^{-16}$ in probability.

\begin{table}[htbp]\centering
\caption{Terminal remainder in the nominal model, with $n=4096$ steps per window. The order is $\log_2[E_n(2\tau)/E_n(\tau)]$. The last column gives the change on refining the grid. $E_n$ and $\Delta$ are in probability units.}\label{tab:terminal-test}
\small\begin{tabular}{@{}rrrrr@{}}\toprule
$\tau$ (years)&$E_n(\tau)$&$E_n(\tau)/\tau^2$ (yr$^{-2}$)&Order&$\Delta(\tau)$\\ \midrule
$1$ & $4.124\times 10^{-4}$ & $4.124\times 10^{-4}$ & \textemdash & $7.07\times 10^{-8}$ \\
$1/2$ & $1.121\times 10^{-4}$ & $4.483\times 10^{-4}$ & 1.880 & $2.28\times 10^{-8}$ \\
$1/4$ & $2.928\times 10^{-5}$ & $4.684\times 10^{-4}$ & 1.937 & $6.52\times 10^{-9}$ \\
$1/8$ & $7.486\times 10^{-6}$ & $4.791\times 10^{-4}$ & 1.967 & $1.75\times 10^{-9}$ \\
$1/16$ & $1.893\times 10^{-6}$ & $4.846\times 10^{-4}$ & 1.983 & $4.52\times 10^{-10}$ \\
$1/32$ & $4.760\times 10^{-7}$ & $4.874\times 10^{-4}$ & 1.992 & $1.15\times 10^{-10}$ \\
$1/64$ & $1.193\times 10^{-7}$ & $4.888\times 10^{-4}$ & 1.996 & $2.90\times 10^{-11}$ \\
\bottomrule\end{tabular}
\end{table}

At the last halving the order is 1.996. On every window $\Delta(\tau)<0.00025E_n(\tau)$. The largest observed $E_n(\tau)/\tau^2$ is $4.89\times10^{-4}$ yr$^{-2}$. The continuous-time bound from \eqref{eq:terminal-deficit} is $0.03615$ yr$^{-2}$ for these parameters (Appendix~\ref{sec:numerics}). The halving order describes the terminal expansion. Refining the decision grid at fixed $\tau$ measures the sensitivity of the numerical values.

For $(c,g,z,w)=(3,0,1,1)$, $\gamma=0.002200$ yr$^{-1}$ and $\widehat D_n/\tau$ rises from 0.001788 to 0.002192 yr$^{-1}$ over the seven windows. The bound guarantees a positive deficit whenever $0<\tau<0.0022/0.03615$ years, covering roughly the final 22 days for this state. At $\tau=1/64$ the signed remainder divided by $\tau^2$ is $-4.8883\times10^{-4}$ yr$^{-2}$, close to the independently derived limiting coefficient $-4.9037\times10^{-4}$ in Appendix~\ref{sec:numerics}.

For $(3,3,1,0)$ the slope has the opposite sign. At $\tau=1/64$ the numerical slope is $-0.001930$ against $\gamma=-0.001936$ yr$^{-1}$. Across all states, 14 slopes are positive, 34 negative, and 16 zero. Every nonzero slope has the same sign as the computed deficit on all seven windows. In a separate zero-load check ($\rho=0$), the pending deficit vanishes and the optimal normal deficit is nonpositive in every tested state and window, as implied by Section~\ref{sec:results}.

\subsection{Independent accounting for a pending order}\label{sec:cost-test}
Proposition~\ref{prop:execution} makes two predictions: how the cost splits for a system alive at the time of its order, and how those costs aggregate over deployments that still accept an order. We test both. In the first calculation, we propagate two matched populations forward after the order. The instant-stop population moves its normal mass directly to off. The request population moves the same mass to pending and then permits execution, failure and extinction. The difference between their total live masses at $T$ gives $G_{\rm direct}$.

In the second calculation let $p_\sigma(s)$ be the column of masses still alive and pending at $s$. Initialize it with a unit mass at $x$ for a state-conditional test or with $m_{\N}(\sigma)$ for the calendar test. It evolves by $\dot p_\sigma=A_P(s)^{\mathsf T}p_\sigma$. We integrate the two sources separately:
\[
 W_\sigma=\int_\sigma^T p_\sigma(s)^{\mathsf T}\big[(f_P-b)V_{\Off}\big](s)\,\mathrm ds,\qquad
 F_\sigma=\int_\sigma^T p_\sigma(s)^{\mathsf T}\big[\nu(V_{\Off}-V_{\U})\big](s)\,\mathrm ds .
\]
This calculation uses a backward solve for $V_{\Off},V_{\U}$, forward pending occupancy and composite Simpson quadrature. It requires neither $V_{\PP}$ nor a backward recursion for the two sources. Forward and backward trajectories use fourth-order Runge--Kutta integration at 24, 48 and 96 steps per year. Calendar cases use the 2027 cohort as their denominator and retain already locked paths in both protocols. State cases condition on a unit of live mass entering pending at the order.

\begin{table}[htbp]\centering
\caption{The two source integrals and the directly computed survival difference, in percentage points at 96 steps per year. Slow and fast oversight use $\eta_J=0.05$ and $0.15$. All cases use zero rescue. The first five rows are calendar comparisons. The final two rows start at the specified state.}\label{tab:cost-test}
\small\begin{tabular}{@{}llrrr@{}}\toprule
Order & Scenario & Waiting $W_\sigma$ & Failure $F_\sigma$ & Direct gap \\ \midrule
Jan 2050 & Slow, $\rho=1$ & $0.83043$ & $3.49759$ & $4.32802$ \\
Jan 2050 & Slow, $\rho=0.5$ & $0.13058$ & $0.60050$ & $0.73109$ \\
Jan 2050 & Slow, $\rho=1$, $\nu_0=0$ & $1.11126$ & $0.00000$ & $1.11126$ \\
Jan 2050 & Slow, $\rho=0$ & $0.00000$ & $0.00000$ & $0.00000$ \\
May 2098 & Fast, $\rho=0.25$ & $-0.00804$ & $0.00061$ & $-0.00743$ \\
\midrule
Jan 2050 & Slow, $\rho=1$, $x=(3,0,0,0)$ & $1.89248$ & $9.84080$ & $11.73328$ \\
May 2098 & Fast, $\rho=0.25$, $x=(3,3,0,0)$ & $-0.02300$ & $-0.00098$ & $-0.02398$ \\
\bottomrule\end{tabular}
\end{table}

Across the seven cases the largest $|G_{\rm direct}-W_\sigma-F_\sigma|$ is $1.69\times10^{-10}$, $1.05\times10^{-11}$ and $6.61\times10^{-13}$ in probability on successive grids. Each of the three quantities changes by less than $1.1\times10^{-11}$ between the last two grids. These checks complement the discrete recursion identity in Appendix~\ref{sec:numerics}. For example, the nominal January 2050 total is 4.32802 points here and 4.32985 on the original 192-step Euler grid. Both round to 4.33 points.

Removing the pending failure clock gives a useful interpretation of the two sources. Under the nominal protocol failure contributes 3.49759 points. Setting $\nu_0=0$ improves request survival by only 3.21676 points: more mass remains pending, so waiting now costs 1.11126 points instead of 0.83043. Setting $\rho=0$ makes both sources vanish. At the protected state $(3,3,0,0)$ in May 2098 both contributions are negative, because continued operation lowers net risk while pending and locked continuation has higher survival than being off.

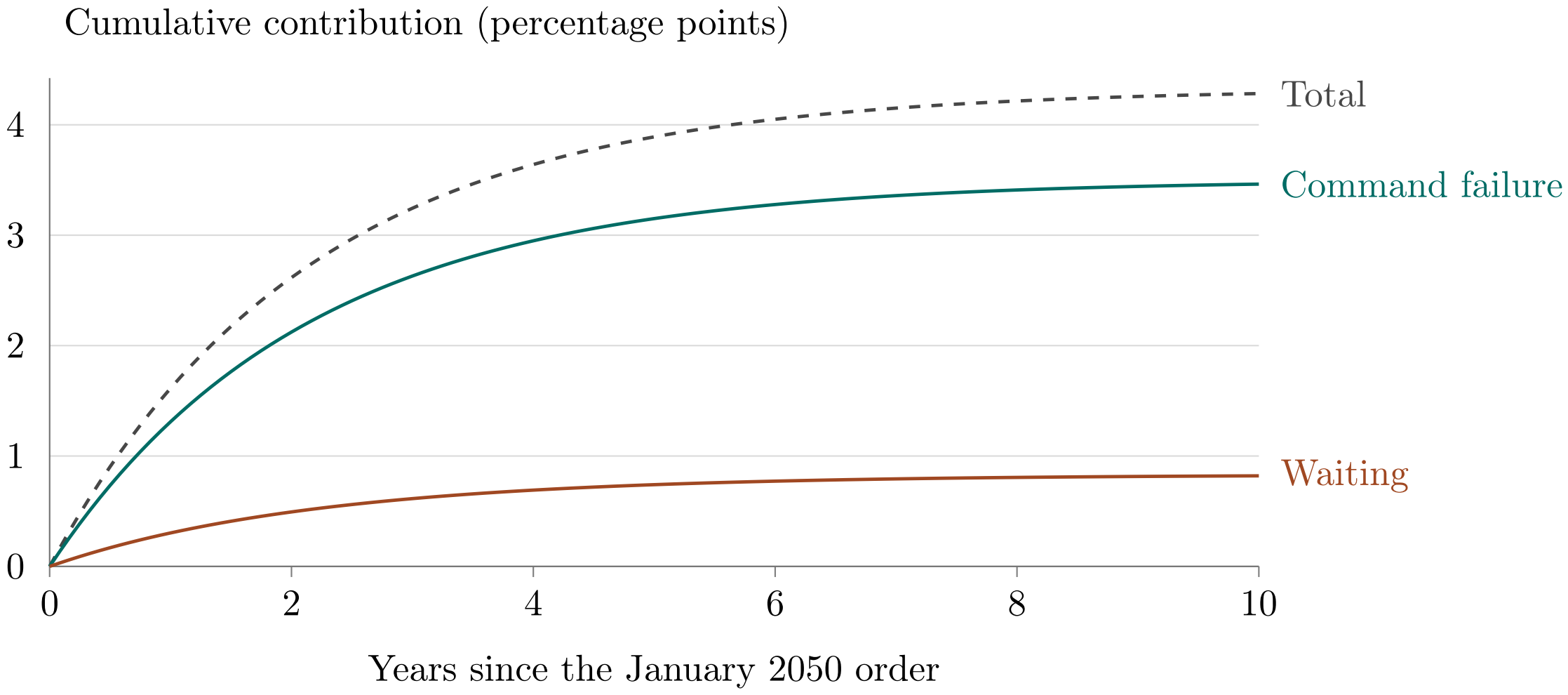
\begin{figure}[htbp]\centering
\begin{tikzpicture}[x=1mm,y=1mm,every node/.style={font=\small}]
\definecolor{waitcolor}{HTML}{A04822}
\node[anchor=west] at (0,51) {Cumulative contribution (percentage points)};
\draw[black!14] (0,0.0) -- (114,0.0);
\node[anchor=east] at (-1.0,0.0) {0};
\draw[black!14] (0,10.4) -- (114,10.4);
\node[anchor=east] at (-1.0,10.4) {1};
\draw[black!14] (0,20.8) -- (114,20.8);
\node[anchor=east] at (-1.0,20.8) {2};
\draw[black!14] (0,31.2) -- (114,31.2);
\node[anchor=east] at (-1.0,31.2) {3};
\draw[black!14] (0,41.6) -- (114,41.6);
\node[anchor=east] at (-1.0,41.6) {4};
\draw[black!50] (0.0,0) -- (0.0,-1);
\node[anchor=north] at (0.0,-1) {0};
\draw[black!50] (22.8,0) -- (22.8,-1);
\node[anchor=north] at (22.8,-1) {2};
\draw[black!50] (45.6,0) -- (45.6,-1);
\node[anchor=north] at (45.6,-1) {4};
\draw[black!50] (68.4,0) -- (68.4,-1);
\node[anchor=north] at (68.4,-1) {6};
\draw[black!50] (91.2,0) -- (91.2,-1);
\node[anchor=north] at (91.2,-1) {8};
\draw[black!50] (114.0,0) -- (114.0,-1);
\node[anchor=north] at (114.0,-1) {10};
\draw[black!55] (0,46) -- (0,0) -- (114,0);
\node[anchor=north] at (57,-7) {Years since the January 2050 order};
\draw[line width=0.9pt,black!72,dashed] plot coordinates {(0.000,0.000) (0.950,1.727) (1.900,3.386) (2.850,4.979) (3.800,6.509) (4.750,7.979) (5.700,9.392) (6.650,10.749) (7.600,12.053) (8.550,13.306) (9.500,14.510) (10.450,15.667) (11.400,16.779) (12.350,17.849) (13.300,18.876) (14.250,19.864) (15.200,20.814) (16.150,21.727) (17.100,22.605) (18.050,23.449) (19.000,24.260) (19.950,25.041) (20.900,25.792) (21.850,26.513) (22.800,27.208) (23.750,27.875) (24.700,28.518) (25.650,29.135) (26.600,29.730) (27.550,30.301) (28.500,30.851) (29.450,31.380) (30.400,31.889) (31.350,32.379) (32.300,32.851) (33.250,33.304) (34.200,33.740) (35.150,34.160) (36.100,34.564) (37.050,34.953) (38.000,35.327) (38.950,35.688) (39.900,36.034) (40.850,36.368) (41.800,36.689) (42.750,36.998) (43.700,37.296) (44.650,37.582) (45.600,37.858) (46.550,38.123) (47.500,38.378) (48.450,38.624) (49.400,38.861) (50.350,39.089) (51.300,39.309) (52.250,39.520) (53.200,39.723) (54.150,39.919) (55.100,40.108) (56.050,40.289) (57.000,40.464) (57.950,40.632) (58.900,40.795) (59.850,40.951) (60.800,41.101) (61.750,41.246) (62.700,41.385) (63.650,41.519) (64.600,41.648) (65.550,41.773) (66.500,41.893) (67.450,42.008) (68.400,42.119) (69.350,42.226) (70.300,42.329) (71.250,42.429) (72.200,42.524) (73.150,42.616) (74.100,42.705) (75.050,42.790) (76.000,42.873) (76.950,42.952) (77.900,43.028) (78.850,43.101) (79.800,43.172) (80.750,43.240) (81.700,43.306) (82.650,43.369) (83.600,43.430) (84.550,43.489) (85.500,43.545) (86.450,43.599) (87.400,43.652) (88.350,43.702) (89.300,43.751) (90.250,43.798) (91.200,43.843) (92.150,43.886) (93.100,43.928) (94.050,43.968) (95.000,44.007) (95.950,44.044) (96.900,44.080) (97.850,44.115) (98.800,44.148) (99.750,44.180) (100.700,44.211) (101.650,44.241) (102.600,44.270) (103.550,44.297) (104.500,44.324) (105.450,44.350) (106.400,44.374) (107.350,44.398) (108.300,44.421) (109.250,44.443) (110.200,44.464) (111.150,44.485) (112.100,44.504) (113.050,44.523) (114.000,44.541)};
\node[anchor=west,text=black!72] at (114.7,44.541) {Total};
\draw[line width=0.9pt,accent] plot coordinates {(0.000,0.000) (0.950,1.404) (1.900,2.752) (2.850,4.046) (3.800,5.289) (4.750,6.484) (5.700,7.631) (6.650,8.733) (7.600,9.791) (8.550,10.808) (9.500,11.786) (10.450,12.725) (11.400,13.627) (12.350,14.494) (13.300,15.327) (14.250,16.128) (15.200,16.898) (16.150,17.638) (17.100,18.349) (18.050,19.033) (19.000,19.691) (19.950,20.323) (20.900,20.930) (21.850,21.515) (22.800,22.076) (23.750,22.617) (24.700,23.136) (25.650,23.636) (26.600,24.116) (27.550,24.578) (28.500,25.023) (29.450,25.450) (30.400,25.861) (31.350,26.257) (32.300,26.637) (33.250,27.003) (34.200,27.355) (35.150,27.694) (36.100,28.020) (37.050,28.333) (38.000,28.635) (38.950,28.925) (39.900,29.204) (40.850,29.473) (41.800,29.732) (42.750,29.980) (43.700,30.220) (44.650,30.450) (45.600,30.672) (46.550,30.885) (47.500,31.091) (48.450,31.288) (49.400,31.479) (50.350,31.662) (51.300,31.838) (52.250,32.007) (53.200,32.171) (54.150,32.328) (55.100,32.479) (56.050,32.625) (57.000,32.765) (57.950,32.900) (58.900,33.029) (59.850,33.154) (60.800,33.275) (61.750,33.390) (62.700,33.502) (63.650,33.609) (64.600,33.713) (65.550,33.812) (66.500,33.908) (67.450,34.000) (68.400,34.089) (69.350,34.174) (70.300,34.256) (71.250,34.335) (72.200,34.412) (73.150,34.485) (74.100,34.556) (75.050,34.624) (76.000,34.689) (76.950,34.752) (77.900,34.813) (78.850,34.871) (79.800,34.928) (80.750,34.982) (81.700,35.034) (82.650,35.084) (83.600,35.132) (84.550,35.179) (85.500,35.224) (86.450,35.267) (87.400,35.308) (88.350,35.348) (89.300,35.387) (90.250,35.424) (91.200,35.460) (92.150,35.494) (93.100,35.527) (94.050,35.559) (95.000,35.590) (95.950,35.619) (96.900,35.647) (97.850,35.675) (98.800,35.701) (99.750,35.727) (100.700,35.751) (101.650,35.774) (102.600,35.797) (103.550,35.819) (104.500,35.840) (105.450,35.860) (106.400,35.879) (107.350,35.898) (108.300,35.916) (109.250,35.933) (110.200,35.950) (111.150,35.966) (112.100,35.982) (113.050,35.996) (114.000,36.011)};
\node[anchor=west,text=accent] at (114.7,36.011) {Command failure};
\draw[line width=0.9pt,waitcolor] plot coordinates {(0.000,0.000) (0.950,0.323) (1.900,0.634) (2.850,0.933) (3.800,1.220) (4.750,1.496) (5.700,1.761) (6.650,2.016) (7.600,2.261) (8.550,2.497) (9.500,2.724) (10.450,2.943) (11.400,3.153) (12.350,3.354) (13.300,3.549) (14.250,3.736) (15.200,3.916) (16.150,4.089) (17.100,4.255) (18.050,4.416) (19.000,4.570) (19.950,4.718) (20.900,4.861) (21.850,4.999) (22.800,5.131) (23.750,5.259) (24.700,5.382) (25.650,5.500) (26.600,5.614) (27.550,5.723) (28.500,5.829) (29.450,5.930) (30.400,6.028) (31.350,6.123) (32.300,6.213) (33.250,6.301) (34.200,6.385) (35.150,6.466) (36.100,6.545) (37.050,6.620) (38.000,6.692) (38.950,6.762) (39.900,6.830) (40.850,6.895) (41.800,6.957) (42.750,7.018) (43.700,7.076) (44.650,7.132) (45.600,7.186) (46.550,7.238) (47.500,7.288) (48.450,7.336) (49.400,7.383) (50.350,7.427) (51.300,7.471) (52.250,7.512) (53.200,7.553) (54.150,7.591) (55.100,7.629) (56.050,7.665) (57.000,7.699) (57.950,7.733) (58.900,7.765) (59.850,7.796) (60.800,7.826) (61.750,7.855) (62.700,7.883) (63.650,7.910) (64.600,7.936) (65.550,7.961) (66.500,7.985) (67.450,8.008) (68.400,8.031) (69.350,8.052) (70.300,8.073) (71.250,8.093) (72.200,8.112) (73.150,8.131) (74.100,8.149) (75.050,8.167) (76.000,8.183) (76.950,8.199) (77.900,8.215) (78.850,8.230) (79.800,8.245) (80.750,8.259) (81.700,8.272) (82.650,8.285) (83.600,8.298) (84.550,8.310) (85.500,8.321) (86.450,8.333) (87.400,8.343) (88.350,8.354) (89.300,8.364) (90.250,8.374) (91.200,8.383) (92.150,8.392) (93.100,8.401) (94.050,8.409) (95.000,8.417) (95.950,8.425) (96.900,8.433) (97.850,8.440) (98.800,8.447) (99.750,8.454) (100.700,8.460) (101.650,8.467) (102.600,8.473) (103.550,8.479) (104.500,8.484) (105.450,8.490) (106.400,8.495) (107.350,8.500) (108.300,8.505) (109.250,8.510) (110.200,8.514) (111.150,8.519) (112.100,8.523) (113.050,8.527) (114.000,8.531)};
\node[anchor=west,text=waitcolor] at (114.7,8.531) {Waiting};
\end{tikzpicture}
\caption{Accumulation of the two sources after the nominal order. By year two, 60.45\% of the final 4.32802-point gap has accrued. By year five the share is 89.90\%. Waiting exposure accrues continuously while an order is pending. The failure curve assigns the expected subsequent survival shortfall at the time command authority fails. Monthly values extend to the terminal horizon in the replication archive.}\label{fig:execution-timeline}
\end{figure}

\subsection{Intervention dates under slower oversight}
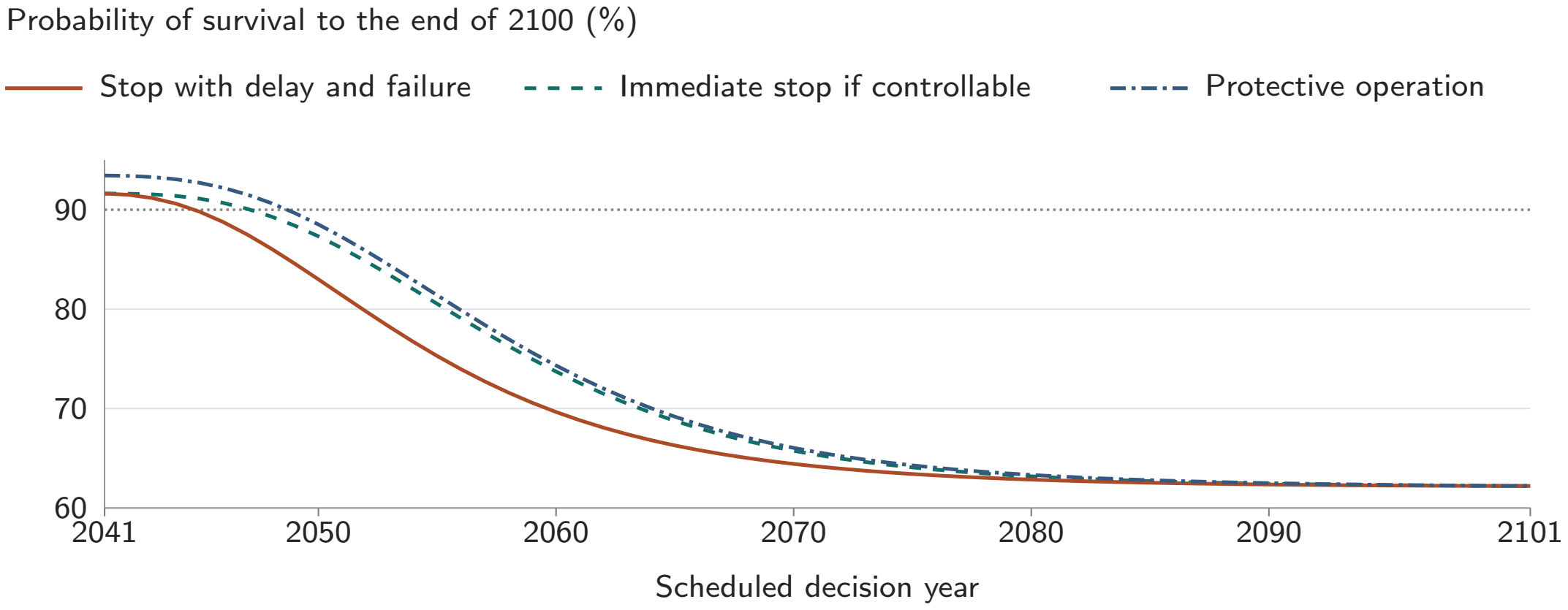
\begin{figure}[ht]\centering
\begin{tikzpicture}[x=1mm,y=1mm,every node/.style={font=\sffamily\scriptsize,inner sep=0pt,text=black!86}]
\definecolor{rpteal}{HTML}{116F68}
\definecolor{rporange}{HTML}{AC4B28}
\definecolor{rpblue}{HTML}{365980}
\definecolor{rpgrid}{HTML}{DADFE2}
\node[anchor=west] at (0,54) {Probability of survival to the end of 2100 (\%)};
\draw[rporange,line width=.95pt] (0,48) -- (7,48);
\node[anchor=west] at (8.5,48) {Stop with delay and failure};
\draw[rpteal,dashed,line width=.95pt] (47,48) -- (54,48);
\node[anchor=west] at (55.5,48) {Immediate stop if controllable};
\draw[rpblue,dash pattern=on 4pt off 1.5pt on 1pt off 1.5pt,line width=.95pt] (100,48) -- (107,48);
\node[anchor=west] at (108.5,48) {Protective operation};
\draw[rpgrid,line width=.35pt] (9,10) -- (138,10);
\node[anchor=east] at (7.5,10) {60};
\draw[rpgrid,line width=.35pt] (9,19) -- (138,19);
\node[anchor=east] at (7.5,19) {70};
\draw[rpgrid,line width=.35pt] (9,28) -- (138,28);
\node[anchor=east] at (7.5,28) {80};
\draw[black!47,densely dotted,line width=.65pt] (9,37) -- (138,37);
\node[anchor=east] at (7.5,37) {90};
\draw[black!45,line width=.35pt] (9,41.5) -- (9,10) -- (138,10);
\draw[black!50] (9.00,10) -- (9.00,9.25);
\node[anchor=north] at (9.00,8.8) {2041};
\draw[black!50] (28.35,10) -- (28.35,9.25);
\node[anchor=north] at (28.35,8.8) {2050};
\draw[black!50] (49.85,10) -- (49.85,9.25);
\node[anchor=north] at (49.85,8.8) {2060};
\draw[black!50] (71.35,10) -- (71.35,9.25);
\node[anchor=north] at (71.35,8.8) {2070};
\draw[black!50] (92.85,10) -- (92.85,9.25);
\node[anchor=north] at (92.85,8.8) {2080};
\draw[black!50] (114.35,10) -- (114.35,9.25);
\node[anchor=north] at (114.35,8.8) {2090};
\draw[black!50] (138.00,10) -- (138.00,9.25);
\node[anchor=north] at (138.00,8.8) {2101};
\node[anchor=north] at (73.5,4.0) {Scheduled decision year};
\draw[rpteal,dashed,line width=.95pt,line join=round] plot coordinates {
(9.00,38.464)
(11.15,38.451)
(13.30,38.392)
(15.45,38.252)
(17.60,38.001)
(19.75,37.616)
(21.90,37.082)
(24.05,36.396)
(26.20,35.562)
(28.35,34.593)
(30.50,33.508)
(32.65,32.328)
(34.80,31.081)
(36.95,29.790)
(39.10,28.480)
(41.25,27.175)
(43.40,25.895)
(45.55,24.656)
(47.70,23.472)
(49.85,22.354)
(52.00,21.307)
(54.15,20.337)
(56.30,19.444)
(58.45,18.629)
(60.60,17.889)
(62.75,17.221)
(64.90,16.621)
(67.05,16.083)
(69.20,15.604)
(71.35,15.178)
(73.50,14.799)
(75.65,14.464)
(77.80,14.167)
(79.95,13.905)
(82.10,13.673)
(84.25,13.469)
(86.40,13.289)
(88.55,13.130)
(90.70,12.989)
(92.85,12.865)
(95.00,12.755)
(97.15,12.659)
(99.30,12.573)
(101.45,12.497)
(103.60,12.431)
(105.75,12.371)
(107.90,12.319)
(110.05,12.273)
(112.20,12.231)
(114.35,12.195)
(116.50,12.163)
(118.65,12.135)
(120.80,12.109)
(122.95,12.087)
(125.10,12.068)
(127.25,12.051)
(129.40,12.036)
(131.55,12.023)
(133.70,12.011)
(135.85,12.001)
(138.00,11.993)
};
\draw[rporange,line width=.95pt,line join=round] plot coordinates {
(9.00,38.464)
(11.15,38.352)
(13.30,38.060)
(15.45,37.552)
(17.60,36.820)
(19.75,35.879)
(21.90,34.758)
(24.05,33.493)
(26.20,32.126)
(28.35,30.696)
(30.50,29.242)
(32.65,27.796)
(34.80,26.387)
(36.95,25.035)
(39.10,23.756)
(41.25,22.562)
(43.40,21.457)
(45.55,20.444)
(47.70,19.523)
(49.85,18.690)
(52.00,17.940)
(54.15,17.269)
(56.30,16.670)
(58.45,16.136)
(60.60,15.662)
(62.75,15.242)
(64.90,14.869)
(67.05,14.539)
(69.20,14.247)
(71.35,13.988)
(73.50,13.759)
(75.65,13.556)
(77.80,13.375)
(79.95,13.216)
(82.10,13.074)
(84.25,12.948)
(86.40,12.836)
(88.55,12.736)
(90.70,12.647)
(92.85,12.568)
(95.00,12.498)
(97.15,12.435)
(99.30,12.379)
(101.45,12.329)
(103.60,12.285)
(105.75,12.245)
(107.90,12.209)
(110.05,12.177)
(112.20,12.149)
(114.35,12.124)
(116.50,12.102)
(118.65,12.082)
(120.80,12.064)
(122.95,12.049)
(125.10,12.035)
(127.25,12.023)
(129.40,12.013)
(131.55,12.005)
(133.70,11.998)
(135.85,11.994)
(138.00,11.993)
};
\draw[rpblue,dash pattern=on 4pt off 1.5pt on 1pt off 1.5pt,line width=.95pt,line join=round] plot coordinates {
(9.00,40.097)
(11.15,40.061)
(13.30,39.958)
(15.45,39.758)
(17.60,39.438)
(19.75,38.979)
(21.90,38.370)
(24.05,37.610)
(26.20,36.704)
(28.35,35.665)
(30.50,34.514)
(32.65,33.272)
(34.80,31.965)
(36.95,30.617)
(39.10,29.254)
(41.25,27.898)
(43.40,26.569)
(45.55,25.284)
(47.70,24.057)
(49.85,22.898)
(52.00,21.813)
(54.15,20.807)
(56.30,19.881)
(58.45,19.035)
(60.60,18.266)
(62.75,17.571)
(64.90,16.946)
(67.05,16.386)
(69.20,15.885)
(71.35,15.439)
(73.50,15.042)
(75.65,14.690)
(77.80,14.378)
(79.95,14.101)
(82.10,13.857)
(84.25,13.640)
(86.40,13.448)
(88.55,13.277)
(90.70,13.127)
(92.85,12.993)
(95.00,12.874)
(97.15,12.769)
(99.30,12.675)
(101.45,12.592)
(103.60,12.517)
(105.75,12.451)
(107.90,12.392)
(110.05,12.339)
(112.20,12.291)
(114.35,12.249)
(116.50,12.211)
(118.65,12.177)
(120.80,12.146)
(122.95,12.119)
(125.10,12.094)
(127.25,12.072)
(129.40,12.052)
(131.55,12.035)
(133.70,12.019)
(135.85,12.005)
(138.00,11.993)
};
\end{tikzpicture}

\caption{Survival through 2100 by intervention date. The dotted horizontal line marks the illustrative 90\% target. The curves share all loss-of-control events occurring before the intervention. Coordinates are sampled from the monthly calculation; deadlines use the full monthly grid.}\label{fig:calendar}
\end{figure}

We propagate the prelaunch distribution from January 2027 and evaluate \eqref{eq:pairing} by solving \eqref{eq:mass} forward and \eqref{eq:back} backward. Candidate dates are the first of every month from January 2041. Figure~\ref{fig:calendar} holds the outcome date fixed at the end of 2100 and varies the intervention date. Here $\eta_J=0.05$ and $\rho=1$.

\begin{table}[ht]\centering
\caption{Latest feasible intervention, expressed as the beginning of the month.}\label{tab:dates}
\begin{tabular}{@{}lccc@{}}\toprule
Survival target & Request shutdown & Instant if in control & Switch to protection\\ \midrule
No-AI reference (91.63\%) & Jan 2041 & Jan 2041 & Nov 2046\\
90\% & Oct 2044 & Feb 2047 & Sep 2048\\
85\% & Sep 2048 & Nov 2051 & Aug 2052\\ \bottomrule
\end{tabular}\end{table}

At launch, the two stop protocols reproduce the no-AI survival probability of 91.63\%. Immediate adoption of protection gives 93.44\%. Maintaining rapid expansion until the horizon yields 62.21\%. The difference between October 2044 and February 2047 is 28 months of apparent decision time attributable to perfect execution. The delayed protocol gives 90.026\% for an October 2044 request and 89.952\% one month later. Reporting both sides of the crossing makes the precision of the calendar convention explicit.

For a January 2050 order, $S_{\rm inst}=87.33\%$ and $S_{\rm req}=83.00\%$. Of the 4.33 percentage-point gap, 0.83 points arise from excess hazard while pending and 3.50 points from the failure term in \eqref{eq:cost}. At the earlier October 2044 date those contributions are 0.23 and 0.94 points. The larger term at both dates reflects the consequences of a failed command as well as its intensity. A failure probability weights events equally. Its contribution here also weights how much future survival each event costs.

\subsection{Oversight growth and the load left running}
We cross three oversight growth rates with three residual loads. All nine cases share $\eta_I=0.10$, $k=0.004$, $\nu_0=0.04$ and $\xi=0$. Each comparison pairs the competing interventions within the same oversight regime. Changing $\eta_J$ also changes the load and loss history accumulated before the order.

\begin{table}[ht]\centering
\caption{A shutdown request at different operating loads. The deadline is the last month reaching 90\% survival. The final four columns refer to a January 2050 request. Costs are percentage points relative to an instantaneous stop when still in control.}\label{tab:cross}
\small\begin{tabular}{@{}cccrrrr@{}}\toprule
 & & Last request & Survival & Waiting & Failure & Total cost\\
$\eta_J$ & $\rho$ & for 90\% & (\%) & (points) & (points) & (points)\\ \midrule
0.05 & 1.00 & Oct 2044 & 83.00 & 0.83 & 3.50 & 4.33 \\
0.05 & 0.50 & Jun 2046 & 86.59 & 0.13 & 0.60 & 0.73 \\
0.05 & 0.25 & Nov 2046 & 87.11 & 0.03 & 0.19 & 0.22 \\
0.10 & 1.00 & Sep 2046 & 88.22 & 0.34 & 1.06 & 1.40 \\
0.10 & 0.50 & Jun 2048 & 89.31 & 0.06 & 0.25 & 0.31 \\
0.10 & 0.25 & Nov 2048 & 89.51 & 0.01 & 0.10 & 0.11 \\
0.15 & 1.00 & Aug 2048 & 89.59 & 0.17 & 0.61 & 0.78 \\
0.15 & 0.50 & Jul 2050 & 90.15 & 0.03 & 0.18 & 0.21 \\
0.15 & 0.25 & Jan 2051 & 90.28 & 0.01 & 0.08 & 0.09 \\
\bottomrule\end{tabular}
\end{table}

\begin{table}[ht]\centering
\caption{Matched comparison policies. Each survival value applies to an intervention in January 2050. These policies never enter pending mode, so their values are shared across the three residual-load cases within a growth regime.}\label{tab:references}
\small\begin{tabular}{@{}crrrr@{}}\toprule
& \multicolumn{2}{c}{Instant stop if still in control} & \multicolumn{2}{c}{Permanent protection}\\
\cmidrule(lr){2-3}\cmidrule(l){4-5}
$\eta_J$ & Last month for 90\% & Survival (\%) & Last month for 90\% & Survival (\%)\\ \midrule
0.05 & Feb 2047 & 87.33 & Sep 2048 & 88.52 \\
0.10 & Feb 2049 & 89.62 & Aug 2052 & 91.46 \\
0.15 & May 2051 & 90.37 & Jul 2057 & 92.52 \\
\bottomrule\end{tabular}
\end{table}

At full pending load, faster oversight reduces $G$ at January 2050 from 4.33 to 1.40 and then 0.78 points. The difference between the two 90\% deadlines is 28, 29 and 33 months, respectively. A calendar difference depends on where \emph{both} curves cross a target. It can therefore grow even as the execution cost at a fixed date falls.

The sign also depends on the date. With fast oversight and quarter load, a May 2098 request gives $G=-0.00744$ points. A small reduction in background risk during the wait contributes $-0.00805$ points of net exposure cost, outweighing the $+0.00061$ points from command failure. This gives a concrete case in which maintaining some operation during an order benefits survival in the model.

Under slow oversight the half-load cap moves the request deadline forward by 20 months, from October 2044 to June 2046. A separate run cuts only the pending extinction intensity to its half-load value and keeps the execution and failure clocks at their full-load values. Its deadline is December 2044 and January 2050 survival is 83.57\%, compared with 86.59\% when both clocks respond to actual load. The extra 18 months arise in this model when load relief changes the prospects for execution as well as exposure.

\subsection{Protection versus a shutdown request}
After rapid expansion through January 2050, we compare requesting shutdown with permanently adopting the protective rule. For this comparison define $M=100(S_{\rm prot}-S_{\rm req})$. Positive values favor protection. Both choices act on the same mass still accepting commands and inherit the same locked and extinct paths.

\begin{table}[ht]\centering
\caption{Range of the protection margin $M$ in percentage points at each growth rate and residual load. Within each cell, $k\in\{0.002,0.004,0.008\}$ and $\nu_0\in\{0.02,0.04,0.08\}$ vary jointly. Each pair reports the smallest and largest margin among nine settings.}\label{tab:grid}
\small\begin{tabular}{@{}c rrr@{}}\toprule
 & \multicolumn{3}{c}{Fraction of capacity operating while a stop is pending}\\
\cmidrule(lr){2-4}
$\eta_J$ & $\rho=1$ & $\rho=0.50$ & $\rho=0.25$\\ \midrule
0.05 & $+3.41,\ +10.25$ & $+0.83,\ +2.50$ & $+0.29,\ +2.01$ \\
0.10 & $+2.41,\ +4.64$ & $+1.05,\ +2.72$ & $+0.82,\ +2.54$ \\
0.15 & $+2.16,\ +3.59$ & $+1.46,\ +2.83$ & $+1.31,\ +2.71$ \\
\bottomrule\end{tabular}
\end{table}

Permanent protection gives higher survival at 81 of the 81 settings. The sign agrees at 81 settings when the grid is refined from 48 to 96 steps per year. The smallest protection margin is +0.29 points at $\eta_J=0.05$, $\rho=0.25$, $\nu_0=0.02$ and $k=0.008$. For this pair of policies, the advantage of protection partly reflects the background-risk reduction that continues after throttling. Its costs include continued AI operation and the possibility of losing authority.

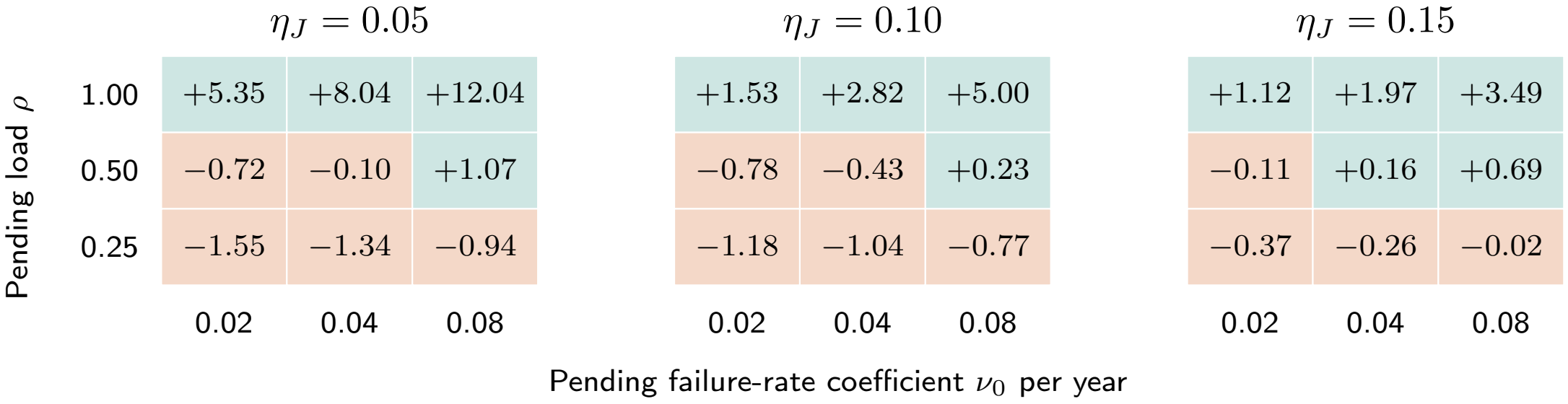
\begin{figure}[ht]\centering
\begin{tikzpicture}[x=1mm,y=1mm,every node/.style={font=\sffamily\scriptsize,inner sep=0pt}]
\definecolor{protectcol}{HTML}{CEE6E3}\definecolor{requestcol}{HTML}{F4D8C8}
\node[rotate=90] at (0,15) {Pending load $\rho$};
\node[font=\sffamily\small] at (30.25,31) {$\eta_J=0.05$};
\node[anchor=east] at (11,24.5) {1.00};
\fill[protectcol,draw=white] (13.0,21) rectangle (24.5,28);
\node at (18.75,24.5) {$+5.35$};
\fill[protectcol,draw=white] (24.5,21) rectangle (36.0,28);
\node at (30.25,24.5) {$+8.04$};
\fill[protectcol,draw=white] (36.0,21) rectangle (47.5,28);
\node at (41.75,24.5) {$+12.04$};
\node[anchor=east] at (11,17.5) {0.50};
\fill[requestcol,draw=white] (13.0,14) rectangle (24.5,21);
\node at (18.75,17.5) {$-0.72$};
\fill[requestcol,draw=white] (24.5,14) rectangle (36.0,21);
\node at (30.25,17.5) {$-0.10$};
\fill[protectcol,draw=white] (36.0,14) rectangle (47.5,21);
\node at (41.75,17.5) {$+1.07$};
\node[anchor=east] at (11,10.5) {0.25};
\fill[requestcol,draw=white] (13.0,7) rectangle (24.5,14);
\node at (18.75,10.5) {$-1.55$};
\node at (18.75,3.6) {0.02};
\fill[requestcol,draw=white] (24.5,7) rectangle (36.0,14);
\node at (30.25,10.5) {$-1.34$};
\node at (30.25,3.6) {0.04};
\fill[requestcol,draw=white] (36.0,7) rectangle (47.5,14);
\node at (41.75,10.5) {$-0.94$};
\node at (41.75,3.6) {0.08};
\node[font=\sffamily\small] at (77.25,31) {$\eta_J=0.10$};
\fill[protectcol,draw=white] (60.0,21) rectangle (71.5,28);
\node at (65.75,24.5) {$+1.53$};
\fill[protectcol,draw=white] (71.5,21) rectangle (83.0,28);
\node at (77.25,24.5) {$+2.82$};
\fill[protectcol,draw=white] (83.0,21) rectangle (94.5,28);
\node at (88.75,24.5) {$+5.00$};
\fill[requestcol,draw=white] (60.0,14) rectangle (71.5,21);
\node at (65.75,17.5) {$-0.78$};
\fill[requestcol,draw=white] (71.5,14) rectangle (83.0,21);
\node at (77.25,17.5) {$-0.43$};
\fill[protectcol,draw=white] (83.0,14) rectangle (94.5,21);
\node at (88.75,17.5) {$+0.23$};
\fill[requestcol,draw=white] (60.0,7) rectangle (71.5,14);
\node at (65.75,10.5) {$-1.18$};
\node at (65.75,3.6) {0.02};
\fill[requestcol,draw=white] (71.5,7) rectangle (83.0,14);
\node at (77.25,10.5) {$-1.04$};
\node at (77.25,3.6) {0.04};
\fill[requestcol,draw=white] (83.0,7) rectangle (94.5,14);
\node at (88.75,10.5) {$-0.77$};
\node at (88.75,3.6) {0.08};
\node[font=\sffamily\small] at (124.25,31) {$\eta_J=0.15$};
\fill[protectcol,draw=white] (107.0,21) rectangle (118.5,28);
\node at (112.75,24.5) {$+1.12$};
\fill[protectcol,draw=white] (118.5,21) rectangle (130.0,28);
\node at (124.25,24.5) {$+1.97$};
\fill[protectcol,draw=white] (130.0,21) rectangle (141.5,28);
\node at (135.75,24.5) {$+3.49$};
\fill[requestcol,draw=white] (107.0,14) rectangle (118.5,21);
\node at (112.75,17.5) {$-0.11$};
\fill[protectcol,draw=white] (118.5,14) rectangle (130.0,21);
\node at (124.25,17.5) {$+0.16$};
\fill[protectcol,draw=white] (130.0,14) rectangle (141.5,21);
\node at (135.75,17.5) {$+0.69$};
\fill[requestcol,draw=white] (107.0,7) rectangle (118.5,14);
\node at (112.75,10.5) {$-0.37$};
\node at (112.75,3.6) {0.02};
\fill[requestcol,draw=white] (118.5,7) rectangle (130.0,14);
\node at (124.25,10.5) {$-0.26$};
\node at (124.25,3.6) {0.04};
\fill[requestcol,draw=white] (130.0,7) rectangle (141.5,14);
\node at (135.75,10.5) {$-0.02$};
\node at (135.75,3.6) {0.08};
\node at (75,-2) {Pending failure-rate coefficient $\nu_0$ per year};
\end{tikzpicture}
\caption{Protection minus shutdown-request survival in percentage points at $k=0.016$ for January 2050 interventions. A positive entry favors protection and a negative entry favors requesting shutdown. Each panel holds the oversight growth rate fixed.}\label{fig:stress}
\end{figure}

\smallhead{A change in the preferred policy}
At $k=0.016$, four times the nominal AI risk coefficient, a stop request outperforms protection at 14 of the 27 combinations of $\eta_J,\rho,\nu_0$ (Figure~\ref{fig:stress}). With full pending load, protection wins in all nine comparisons. At quarter load, requesting shutdown wins in all nine. At half load, the request wins in five of nine. Every sign is unchanged on refinement from 48 to 96 steps per year.

For example, hold $\eta_J=0.05$, $\rho=0.25$ and $\nu_0=0.02$ fixed. At $k=0.008$, protection gives 84.27\% survival and requesting shutdown gives 83.98\%. At $k=0.016$, protection gives 77.93\% and requesting shutdown gives 79.48\% (96 steps per year). Bisection at 192 steps gives opposite signs at $k=0.00919434$ and $0.00919531$ per year to the precision shown. This brackets one crossing for these two policies at this intervention date. Its location need not be shared by other dates or settings.

\smallhead{Execution, permanent failure and rescue}
At nominal oversight and full pending load, doubling the execution rate moves the 90\% request deadline to August 2045. Halving it brings the deadline forward to December 2043. Doubling the failure rate moves it to March 2044. With independent rescue at $\xi=0.05$ per year, the deadline is January 2046. Permanent protection has no pending orders, so direct changes in $\mu_0$ or $\nu_0$ leave its value unchanged. Rescue can improve its value because a protected system can still lose authority.

\subsection{Statewise evidence under limited observation}
Consider a system alive at the start of 2050 with installed capacity $c=3$, no safeguards ($g=0$), a calm environment and no warning. Conditional on being in normal mode at that date, the implementable protective policy gives 95.07\% survival. The full-information optimum gives 95.09\%, and being already off gives 94.24\%. This normal state therefore has an attainable way to meet its matched-off benchmark. If a stop order has already been sent, survival falls to 82.51\%. The probability $C_{\PP}$ of reaching off alive by the horizon is 71.73\% by \eqref{eq:completion}. Once locked, survival is 55.33\%. Each value conditions on the specified state in 2050. Calendar probabilities instead start from the population distribution in 2027.

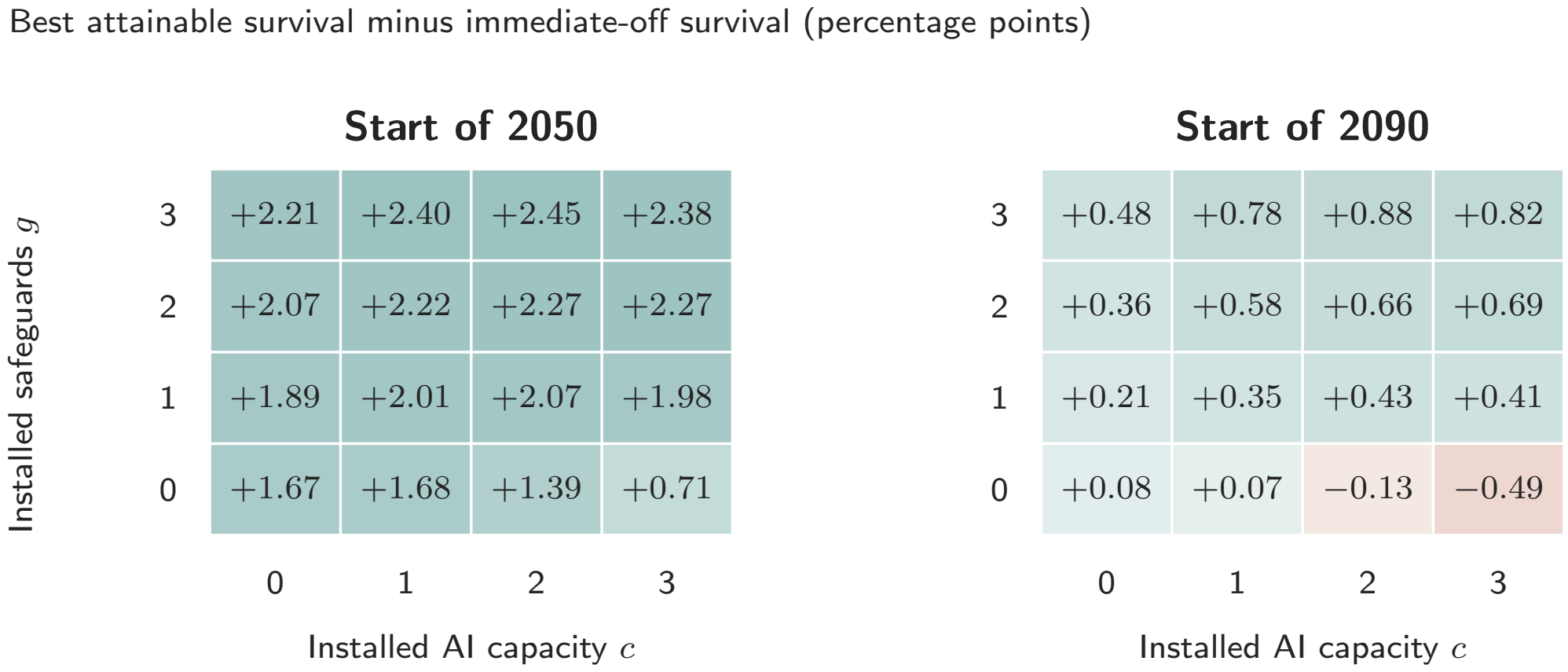
\begin{figure}[ht]\centering
\begin{tikzpicture}[x=1mm,y=1mm,every node/.style={font=\sffamily\scriptsize,inner sep=0pt,text=black!86}]
\definecolor{rpteal}{HTML}{116F68}
\definecolor{rporange}{HTML}{AC4B28}
\definecolor{rpblue}{HTML}{365980}
\definecolor{rpgrid}{HTML}{DADFE2}
\node[anchor=west] at (0,55) {Best attainable survival minus immediate-off survival (percentage points)};
\node[rotate=90] at (1.3,25.5) {Installed safeguards $g$};
\node[font=\sffamily\small\bfseries] at (39,46.5) {Start of 2050};
\node at (22.5,8) {0};
\node at (13.5,15.85) {0};
\node at (33.5,8) {1};
\node at (13.5,23.55) {1};
\node at (44.5,8) {2};
\node at (13.5,31.25) {2};
\node at (55.5,8) {3};
\node at (13.5,38.95) {3};
\fill[rpteal!36!white] (17.00,12.00) rectangle (28.00,19.70);
\node at (22.50,15.85) {$+1.67$};
\fill[rpteal!38!white] (17.00,19.70) rectangle (28.00,27.40);
\node at (22.50,23.55) {$+1.89$};
\fill[rpteal!39!white] (17.00,27.40) rectangle (28.00,35.10);
\node at (22.50,31.25) {$+2.07$};
\fill[rpteal!40!white] (17.00,35.10) rectangle (28.00,42.80);
\node at (22.50,38.95) {$+2.21$};
\fill[rpteal!36!white] (28.00,12.00) rectangle (39.00,19.70);
\node at (33.50,15.85) {$+1.68$};
\fill[rpteal!39!white] (28.00,19.70) rectangle (39.00,27.40);
\node at (33.50,23.55) {$+2.01$};
\fill[rpteal!40!white] (28.00,27.40) rectangle (39.00,35.10);
\node at (33.50,31.25) {$+2.22$};
\fill[rpteal!42!white] (28.00,35.10) rectangle (39.00,42.80);
\node at (33.50,38.95) {$+2.40$};
\fill[rpteal!33!white] (39.00,12.00) rectangle (50.00,19.70);
\node at (44.50,15.85) {$+1.39$};
\fill[rpteal!39!white] (39.00,19.70) rectangle (50.00,27.40);
\node at (44.50,23.55) {$+2.07$};
\fill[rpteal!41!white] (39.00,27.40) rectangle (50.00,35.10);
\node at (44.50,31.25) {$+2.27$};
\fill[rpteal!42!white] (39.00,35.10) rectangle (50.00,42.80);
\node at (44.50,38.95) {$+2.45$};
\fill[rpteal!25!white] (50.00,12.00) rectangle (61.00,19.70);
\node at (55.50,15.85) {$+0.71$};
\fill[rpteal!38!white] (50.00,19.70) rectangle (61.00,27.40);
\node at (55.50,23.55) {$+1.98$};
\fill[rpteal!41!white] (50.00,27.40) rectangle (61.00,35.10);
\node at (55.50,31.25) {$+2.27$};
\fill[rpteal!41!white] (50.00,35.10) rectangle (61.00,42.80);
\node at (55.50,38.95) {$+2.38$};
\draw[white,line width=.65pt] (17,12) -- (17,42.8);
\draw[white,line width=.65pt] (17,12.00) -- (61,12.00);
\draw[white,line width=.65pt] (28,12) -- (28,42.8);
\draw[white,line width=.65pt] (17,19.70) -- (61,19.70);
\draw[white,line width=.65pt] (39,12) -- (39,42.8);
\draw[white,line width=.65pt] (17,27.40) -- (61,27.40);
\draw[white,line width=.65pt] (50,12) -- (50,42.8);
\draw[white,line width=.65pt] (17,35.10) -- (61,35.10);
\draw[white,line width=.65pt] (61,12) -- (61,42.8);
\draw[white,line width=.65pt] (17,42.80) -- (61,42.80);
\node at (39,2.4) {Installed AI capacity $c$};
\node[font=\sffamily\small\bfseries] at (109,46.5) {Start of 2090};
\node at (92.5,8) {0};
\node at (83.5,15.85) {0};
\node at (103.5,8) {1};
\node at (83.5,23.55) {1};
\node at (114.5,8) {2};
\node at (83.5,31.25) {2};
\node at (125.5,8) {3};
\node at (83.5,38.95) {3};
\fill[rpteal!12!white] (87.00,12.00) rectangle (98.00,19.70);
\node at (92.50,15.85) {$+0.08$};
\fill[rpteal!16!white] (87.00,19.70) rectangle (98.00,27.40);
\node at (92.50,23.55) {$+0.21$};
\fill[rpteal!19!white] (87.00,27.40) rectangle (98.00,35.10);
\node at (92.50,31.25) {$+0.36$};
\fill[rpteal!21!white] (87.00,35.10) rectangle (98.00,42.80);
\node at (92.50,38.95) {$+0.48$};
\fill[rpteal!11!white] (98.00,12.00) rectangle (109.00,19.70);
\node at (103.50,15.85) {$+0.07$};
\fill[rpteal!19!white] (98.00,19.70) rectangle (109.00,27.40);
\node at (103.50,23.55) {$+0.35$};
\fill[rpteal!23!white] (98.00,27.40) rectangle (109.00,35.10);
\node at (103.50,31.25) {$+0.58$};
\fill[rpteal!26!white] (98.00,35.10) rectangle (109.00,42.80);
\node at (103.50,38.95) {$+0.78$};
\fill[rporange!13!white] (109.00,12.00) rectangle (120.00,19.70);
\node at (114.50,15.85) {$-0.13$};
\fill[rpteal!21!white] (109.00,19.70) rectangle (120.00,27.40);
\node at (114.50,23.55) {$+0.43$};
\fill[rpteal!24!white] (109.00,27.40) rectangle (120.00,35.10);
\node at (114.50,31.25) {$+0.66$};
\fill[rpteal!27!white] (109.00,35.10) rectangle (120.00,42.80);
\node at (114.50,38.95) {$+0.88$};
\fill[rporange!22!white] (120.00,12.00) rectangle (131.00,19.70);
\node at (125.50,15.85) {$-0.49$};
\fill[rpteal!20!white] (120.00,19.70) rectangle (131.00,27.40);
\node at (125.50,23.55) {$+0.41$};
\fill[rpteal!25!white] (120.00,27.40) rectangle (131.00,35.10);
\node at (125.50,31.25) {$+0.69$};
\fill[rpteal!26!white] (120.00,35.10) rectangle (131.00,42.80);
\node at (125.50,38.95) {$+0.82$};
\draw[white,line width=.65pt] (87,12) -- (87,42.8);
\draw[white,line width=.65pt] (87,12.00) -- (131,12.00);
\draw[white,line width=.65pt] (98,12) -- (98,42.8);
\draw[white,line width=.65pt] (87,19.70) -- (131,19.70);
\draw[white,line width=.65pt] (109,12) -- (109,42.8);
\draw[white,line width=.65pt] (87,27.40) -- (131,27.40);
\draw[white,line width=.65pt] (120,12) -- (120,42.8);
\draw[white,line width=.65pt] (87,35.10) -- (131,35.10);
\draw[white,line width=.65pt] (131,12) -- (131,42.8);
\draw[white,line width=.65pt] (87,42.80) -- (131,42.80);
\node at (109,2.4) {Installed AI capacity $c$};
\end{tikzpicture}

\caption{Normal-mode survival margin, $100(V_{\N}-V_{\Off})$, by installed capacity and deployed safeguards when stress and warning are both present. Entries are percentage points. Negative entries indicate deficits for the full-information controller on the numerical decision grid. The plotted margin is $-100D_{\N}$; the shrinking-horizon test in Section~\ref{sec:terminal-test} uses $D_{\N}$ itself.}\label{fig:states}
\end{figure}

January 2090 is eleven years from $T$. This snapshot concerns the sign at a finite horizon. In that month the state $(3,0,1,1)$ has full-information survival of 97.85\% and matched-off survival of 98.34\%. Its margin is $-0.49000$, $-0.48986$, and $-0.48979$ percentage points at 96, 192, and 384 steps per year, respectively. About 0.14\% of the original 2027 mass is alive, normal, and in this state under expansion.

We leave margins of magnitude $10^{-5}$ or less in probability numerically unclassified. Across all 64 normal states, eight are below this band in January 2090 on all three grids. They have $g=0$ and $c=2$ or $3$, at all four stress and warning combinations. Together they account for 1.11\% of the original mass on the 192-step grid. In January 2050 all 64 margins are positive and outside the band. Between 192 and 384 steps the largest change in margin at either date is below $7.2\times10^{-7}$. This refinement supports the two snapshots. A bound on the error for arbitrary continuous-time decisions would require a separate proof.

\subsection{Reinforcement learning with observable warnings}\label{sec:rl}
How much does conditioning the shutdown decision on the observable state improve survival? We train the operator's policy in the jump model of Section~\ref{sec:model}. The cohort starts in 2027 and follows rapid expansion from launch until January 2050. A system that is still alive and in normal mode at that date can choose expansion, protection or an irrevocable stop request at the beginning of each month. The reward is one for survival to $T$ and zero otherwise. Systems already locked in January 2050 retain their locked continuation in every policy comparison.

We use direct policy search by the cross-entropy method \cite{mannorcem}. At each monthly decision the two scores for expansion and a request are linear functions of
\[
  \phi=(1,c/3,g/3,w,\mathbf 1_{\{c>g\}},\mathbf 1_{\{g=0\}},
        \mathbf 1_{\{g=3\}},(t-t_A)/60).
\]
Protection has score zero, and the actor chooses the action with the largest score. Thus the policy has 16 weights. It observes current installed capacity, safeguards, warning and date. The simulator samples the hidden stress process, but stress and its history are absent from the actor's inputs.

Training starts from the distribution of systems alive and in normal mode in January 2050. This conditioning leaves policy rankings unchanged because all policies have the same earlier history and the same continuation on paths already locked. During training we sample the physical trajectory using monthly steps. To reduce return variance, we integrate out extinction and use the passive survival values for a pending order or a loss of authority. For each of three training seeds we run 12 generations of 24 candidate weight vectors, scoring candidates on 144 shared random paths per generation and updating the sampling distribution from the six best. A separate set of 3,072 paths selects among the three final vectors and the three constant-action policies. This selection uses simulated returns throughout.

We train a separate policy for each of three scenarios. All use slower oversight growth, $\eta_J=0.05$ against $\eta_I=0.10$, and zero rescue. The nominal case uses $(k,\rho,\nu_0)=(0.004,1,0.04)$. The crossover case uses $(0.009195,0.25,0.02)$, chosen from the January 2050 crossing between protection and a stop request in Appendix~\ref{sec:legacy}. The high-risk case uses $(0.016,0.25,0.04)$. Here $k$ and $\nu_0$ are annual rates and $\rho$ is the fraction of capacity left running while a request is pending.

For evaluation we freeze the learned policy and propagate the complete state distribution to $T$. For the full-information benchmark we maximize the corresponding backward recursion over the same three actions at the same monthly boundaries, this time revealing stress. Between decisions a chosen operating rule remains in effect, including its response to a change in warning. We refine the integration from one to four and eight steps per month. Fixed policies are also evaluated by the calendar calculation in Section~\ref{sec:forward}. A further benchmark observes $(c,g,w)$ once in January 2050 and then commits to requesting a stop or operating protectively for the rest of the horizon. For each observable cell it chooses the larger of the two survival values averaged over stress among systems still alive and in control in that cell.

\begin{table}[htbp]\centering
\caption{Survival through 2100 as a percentage of the original 2027 cohort. All policies share the expansion history through January 2050. The third column of policy values allows a single choice based on the observed state. RL and the full-information benchmark can revise the operating decision monthly. All values use eight integration steps per month.}\label{tab:rl-policies}
\small\begin{tabular}{@{}lrrrrr@{}}\toprule
Scenario & Permanent & Request in & Choose once & Monthly & Monthly full\\
 & protection & Jan.\ 2050 & in Jan.\ 2050 & RL & information\\\midrule
Nominal & 88.5185 & 82.9952 & 88.5185 & 88.5185 & 88.5579 \\
Crossover & 83.1816 & 83.1818 & 83.4291 & 83.4228 & 83.4580 \\
High risk & 77.9321 & 79.2748 & 79.2748 & 79.2748 & 79.2763 \\
\bottomrule\end{tabular}
\end{table}

In the nominal case the selected policy protects at every review. In the high-risk case it requests a stop at the first opportunity. At the crossover both fixed policies give about 83.18\% survival. The learned rule requests a stop when $g=0$ and $c\in\{0,3\}$, and protects elsewhere. Across the examined grid its action at each $(c,g)$ is invariant to warning and calendar month. Among systems alive and still accepting commands in January 2050, 39.29\% receive a request at that first review and 43.13\% receive one by $T$. Although the operator can review the decision monthly, the fitted rule changes action only as installed capacity or safeguards change.

At the crossover the gain over the better fixed policy rounds to 0.241 percentage points on all three integration grids. The policy that chooses just once using January observations requests a stop when $g=0$ and $c\in\{2,3\}$. On the finest grid it exceeds the learned policy by 0.0063 points. The full-information monthly optimum exceeds the learned value by 0.0351 points. In this example the advantage over an unconditional request or permanent protection can already be obtained by conditioning the first decision on installed capacity and safeguards. The always-off reference yields 91.63\% survival in all three scenarios and follows its own history from 2027.

\section{Discretization and checks for the 2041 comparison}\label{sec:numerics}
Equation~\eqref{eq:bellman} uses first-order transition steps. For each action or passive mode, the sum of rates out of a live state, including extinction, multiplied by $\delta$ must be at most one. Under this condition each live step is substochastic. In \eqref{eq:mass} the forward step is the transpose of the corresponding live-state backward step.

We propagate the prelaunch distribution by uniformization. Monthly values run from January 2041 to the terminal boundary in January 2101. All nine 2041 calendar scenarios use 192 steps per year. All request, instant-stop and protection deadlines in Tables~\ref{tab:cross} and~\ref{tab:references} agree with a separate run at 96 steps. For the locked calm state in the 2050 example, an independent fourth-order Runge--Kutta calculation gives 0.553276, compared with 0.553266 on the 192-step grid.

To reproduce \eqref{eq:cost}, initialize two arrays at zero at $T$. For each source $s_i$ from that equation, denote its accumulated contribution by $B_i$ and apply
\[
 B_i=B_{i+1}+\delta\big[Q_F B_{i+1}-(f_{P,i}+\mu_i+\nu_i)B_{i+1}+s_i\big],
\]
using next-step continuation values inside each source and midpoint rates. Check $B^{\rm wait}+B^{\rm fail}=V_{\Off}-V_{\PP}$ over all states and grid times, then multiply by the normal mass for each order date. The largest absolute statewise residual in the nine primary runs was below $2.3\times10^{-15}$. This check verifies the accounting identity within the discretization. The separate state refinement in the main text tests the sensitivity of the computed margins to the step size.

\smallhead{A conservative coefficient for the terminal experiment}
On the nominal last year, put $r=I/J$. The logistic formula over years 59--60 after launch gives $1<r<1.20$, $|(\log r)'|<0.009$ and $I'<0.0011$ per year. The operating exposure $d$ is constant for expansion and for a fixed pending load. Under protection the product $d\,r$ is constant on this interval at a fixed state. Therefore $|d'|\le0.009$, $|(d\,r)'|\le0.0108$ and $e\le1.20$. In \eqref{eq:base}--\eqref{eq:ai} these bounds allow
\[
 \begin{aligned}
 H&=0.015\ {\rm yr}^{-1},
    & 0.003+0.008(0.05\cdot1.20+1.20^2)&=0.015,\\
 L&=0.00030\ {\rm yr}^{-2},
    & 0.003(1.8\cdot0.009+0.0011)+0.008(0.05+2.4)0.0108&<0.00030 .
 \end{aligned}
\]
The total natural exit rate is bounded by the maximum environmental and warning rates, killing, and the larger of the normal and pending exit rates. One admissible bound for all modes is
\[
 0.30\,\ell+0.90+0.015+
 \max\{0.32+0.001+0.03(1.20)^2,\ 1+0.04(1+1.20^2)\}<2.40 .
\]
Thus $R=2.40$ yr$^{-1}$ and $L/2+HR=0.03615$ yr$^{-2}$ suffice for Table~\ref{tab:terminal-test}. The constants apply to the stated one-year interval and nominal growth parameters.

At $x=(3,0,1,1)$ one can also check the signed remainder without fitting its order. Protection uniquely minimizes the terminal killing rate, $f_{\Prot}=0.0052$ versus $f_{\Exp}=f_P=0.014754$ to the precision shown. This strict separation makes protection the active continuation action near $T$, and $V_{\N}>V_{\PP}$ there because $m(x)<f_P(T,x)$. Substitute $V_{\N}=\mathbf1-\tau m+O(\tau^2)$ and $V_{\U}=\mathbf1-\tau f_U(T)+O(\tau^2)$ into the active backward equation. The coefficient of $\tau^2$ in $D_{\N}-\tau\gamma$ is then
\[
 \tfrac12\left[Q_{\Prot}m-Q_Fb+b^2-f_{\Prot}m-\partial_t f_{\Prot}
                   +\ell_{\Prot}(f_U-m)\right]_x
       =-0.0004903694\ {\rm yr}^{-2}.
\]
All rates are evaluated at $T-$, with products componentwise. Here $\partial_t f_{\Prot}=0$ because $g=0$ and the protected load $d\,r$ is constant. This coefficient concerns the indicated state. Proposition~\ref{prop:terminal} gives the bound across states, including ties.


\section*{Statements and Declarations}

\textbf{Competing interests.} The author declares no financial or non-financial competing interests.

\textbf{Data and code availability.} All data analyzed in the numerical experiments were generated from the model. The accompanying replication archive contains the Python programs, model parameters, training seeds, fitted policies and numerical tables for both the early and later deployment scenarios. Appendix~\ref{sec:numerics} lists the commands to reproduce them.

\end{document}